\documentclass[11pt,reqno]{amsart}
\usepackage{amsmath,amsthm,amssymb,microtype}
\usepackage[a4paper,hmargin=31mm,vmargin=30mm]{geometry}
\usepackage[hypertexnames=false,hidelinks]{hyperref}
\newcommand{\beq}{\begin{equation}}
\newcommand{\eneq}{\end{equation}}

\numberwithin{equation}{section}
\newcommand{\proofstep}[1]{\par\smallskip\indent\textbf{#1.}\enspace\ignorespaces}
\newcommand{\DC}{\hyperref[condDC]{\textup{(DC)}}}
\newcommand{\Cu}{\mathrm{Cu}}
\newcommand{\Her}{\operatorname{Her}}
\newcommand{\opK}{\mathbb{K}}
\newcommand{\JS}{\mathcal Z}
\newcommand{\cut}[2]{(#1-#2)_+}
\newcommand{\sd}{<_{\mathrm s}}
\newcommand{\arx}[1]{\href{https://arxiv.org/abs/#1}{\mbox{arXiv:#1}}}
\newtheorem{theorem}{Theorem}[section]
\newtheorem{lemma}[theorem]{Lemma}
\newtheorem{proposition}[theorem]{Proposition}
\newtheorem{corollary}[theorem]{Corollary}
\newcommand{\rk}[1]{\widehat{#1}}
\newcommand{\QT}{\mathrm{QT}_1}
\theoremstyle{definition}
\newtheorem{refdef}[theorem]{Definition}
\newtheorem{question}[theorem]{Question}
\theoremstyle{remark}
\newtheorem{remark}[theorem]{Remark}
\newcommand{\Fin}{\mathrm{F}_{\mathrm{df}}}
\newcommand{\Min}{\otimes_{\min}}
\newcommand{\N}{\mathbb N}
\newcommand{\C}{\mathbb C}
\newcommand{\two}[1]{\|#1\|_{2,X}}

\theoremstyle{plain}
\newtheorem{mainthm}{Theorem}

\hypersetup{pdftitle={Stable rank one and Jiang-Su stability of tensor products},
 pdfauthor={Xuanlong Fu},
 pdfsubject={Cuntz semigroups and tensor products of simple C*-algebras},
 bookmarksnumbered=true}
\title[Stable rank one and tensor products]{Stable rank one and Jiang--Su stability of~tensor~products}
\author{Xuanlong Fu}
\date{}
\begin{document}

\begin{abstract}
We prove that the tensor product of two simple separable nuclear
non-elementary $C^*$-algebras is Jiang--Su stable whenever at least
one of the factors has stable rank one. In particular, the tensor
square of every simple separable nuclear non-elementary $C^*$-algebra
of stable rank one has nuclear dimension at most one.

We show that the Cuntz semigroup of every simple non-elementary
$C^*$-algebra of stable rank one is almost divisible. If the algebra
is unital, it admits a unital embedding of the Jiang--Su algebra.
Neither assertion requires separability or nuclearity.

More generally, let $A$ be a simple separable nuclear $C^*$-algebra
whose Cuntz semigroup is $m$-almost divisible for some nonnegative
integer $m$. Then $A\otimes B$ is tracially Jiang--Su stable for
every simple non-elementary $C^*$-algebra $B$. If the tracial state
space of $A$ is nonempty and weak$^*$ compact, then $A$ has uniform
property $\Gamma$ and is uniformly McDuff.

As an application, we show that the Cuntz semigroup of every simple
unital infinite-dimensional Villadsen algebra of the first type
without strict comparison is almost divisible but not almost
unperforated.
\end{abstract}
\maketitle

\section{Introduction}
A simple separable nuclear non-elementary $C^*$-algebra of stable
rank one may fail strict comparison and have infinite nuclear
dimension. We show that its tensor product with any simple separable
nuclear non-elementary $C^*$-algebra absorbs the Jiang--Su algebra $\JS$.

Recall that $C$ is \emph{$\JS$-stable} if $C\otimes\JS\cong C$.
An algebra is \emph{non-elementary} if it is not isomorphic to the
compact operators on a Hilbert space. All tensor products are minimal.

\begin{mainthm}\label{mainA}
Let $A$ and $B$ be simple separable nuclear non-elementary
$C^*$-algebras. If $A$ has stable rank one, then
\beq\label{eq:absorption}
 (A\otimes B)\otimes\JS\cong A\otimes B .
\eneq
In particular, $\dim_{\mathrm{nuc}}(A\otimes B)\le 1$.
\end{mainthm}

The dimension bound follows from the nuclear dimension theorems of
Castillejos, Evington, Tikuisis, White and Winter
\cite[Theorem~B]{CETWW} and Castillejos and Evington
\cite[Theorem~A]{Dim}. It applies even when \emph{both} factors
have infinite nuclear dimension.

Toms \cite{Toms} defined the \emph{growth rank} of $A$ as the least
$n\ge1$ for which $A^{\otimes n}$ absorbs $\JS$, or $\infty$ if
no such $n$ exists. He constructed simple separable nuclear examples
of every growth rank. Taking $B=A$ in Theorem~\ref{mainA} gives
a sharp upper bound of two in stable rank one. Indeed, Toms'
algebra \cite[Theorem~1.1 and Section~3]{TomsClass} has stable rank
one but fails strict comparison. It therefore fails to absorb
$\JS$ \cite[Theorem~4.5]{R04} and has infinite nuclear dimension
\cite[Theorem~A]{CETWW}, whereas its tensor square has nuclear
dimension at most one.

Toms \cite[Section~4]{Toms} computed growth rank two for several
simple inductive limits using dimension growth. In our proof, stable rank one is used
only to obtain divisibility in $\Cu(A)$.
\subsection{Division in the Cuntz order}
The Cuntz semigroup $\Cu(A)$ records comparison of positive
elements in the stabilization of $A$. To divide a class $x$ by $n$,
one seeks a class $z$ such that $n$ copies fit below $x$ and a
small enlargement of their sum dominates $x$. For projections,
Zhang's approximate halving theorem \cite[Theorem~I(i)]{Zhang}
gives a decomposition into $2^k$ equivalent pieces and a controlled
remainder in simple non-elementary algebras of real rank zero.
For the unit of an arbitrary simple unital infinite-dimensional
algebra, Robert and R{\o}rdam \cite[Example~3.11]{RR} obtained
$nz\le[1_A]\le Nz$ for some finite $N$ depending on $A$ and $n$.

Winter \cite[Definition~2.5(i)]{Winter} introduced almost divisibility
in the study of pure $C^*$-algebras. For separable simple unital
non-elementary algebras of stable rank one, Thiel
\cite[Corollary~8.12]{Thiel20} proved almost divisibility under
almost unperforation. Vaccaro \cite[Corollary~2.4]{Vaccaro} and
the author \cite[Proposition~A.5]{FuRR} obtained tracial divisibility
results in stable rank one. Without strict comparison, inequalities
of ranks need not give inequalities of Cuntz classes. We obtain
the following estimates directly in the order of $\Cu(A)$.

\begin{mainthm}\label{mainB}
Let $A$ be a simple non-elementary $C^*$-algebra of stable rank one.
For every $x\in\Cu(A)$ and $n\in\N$ there is $z\in\Cu(A)$ such that
\beq\label{eq:division}
 nz\le x\le(n+1)z.
\eneq
In particular, $\Cu(A)$ is almost divisible.
\end{mainthm}

Theorem~\ref{mainB} answers two questions of Schafhauser, Tikuisis
and White. The first concerns the examples discussed just before
\cite[Problem~XXVII]{STW}.

\begin{question}[Villadsen algebras of the first type]\label{q:vil}
Let $V$ be a simple unital infinite-dimensional Villadsen algebra
of the first type without strict comparison. Is $\Cu(V)$ almost
divisible?
\end{question}
\noindent\textbf{Answer.} Yes. Such algebras have stable rank one
\cite[Proposition~10]{Villadsen}, so \eqref{eq:division} holds for
every class in $\Cu(V)$.

A $C^*$-algebra is \emph{pure} if its Cuntz semigroup is almost
divisible and almost unperforated. The latter condition means that
$(k+1)s\le kt$ for some $k\in\N$ implies $s\le t$.

\begin{question}[Schafhauser--Tikuisis--White, {\cite[Problem~XXVII(2)]{STW}}]\label{q:pure}
If a simple separable unital $C^*$-algebra has an almost divisible
Cuntz semigroup, must it be pure? What if it is nuclear?
\end{question}
\noindent\textbf{Answer.} No, even for nuclear algebras of stable
rank one. Take one of Villadsen's examples $V$ as in
Question~\ref{q:vil}. Its Cuntz semigroup is almost divisible,
but almost unperforation would imply strict comparison by
Lemma~\ref{trace} and passage to suprema. Remark~\ref{exAGL}
gives a counterexample of real rank zero as well.

\ifdim\dimexpr\pagegoal-\pagetotal\relax<11\baselineskip\newpage\fi
\subsection{Embedding the Jiang--Su algebra}
Elliott and R{\o}rdam \cite[Corollary~3.5(ii)]{ER} constructed a
unital embedding of $\JS$ into every unital algebra of real rank
zero without nonzero finite-dimensional representations.
Dadarlat, Hirshberg, Toms and Winter \cite{DHTW} exhibited a simple
unital infinite-dimensional AH-algebra admitting no such embedding.

\begin{question}[Schafhauser--Tikuisis--White, {\cite[Problem~LXV]{STW}}]\label{q:embed}
Which unital $C^*$-algebras admit a unital embedding of $\JS$?
\end{question}
\noindent\textbf{Answer for simple algebras of stable rank one.}
Precisely the infinite-dimensional ones, by Theorem~\ref{mainC}
below. Necessity follows from the infinite dimension of $\JS$.

Antoine, Perera and Thiel \cite[Proposition~7.6.5]{APT} obtained
a unital embedding of $\JS$ from divisibility of the unit class
under stable rank one and strict comparison. For simple algebras
of stable rank one, we use Theorem~\ref{thm:abstract} to refine
divisors of the unit while preserving a prescribed part of the
preceding divisor (Lemma~\ref{lem:refining}). This gives the following
result without strict comparison.

\begin{mainthm}\label{mainC}
Every simple unital infinite-dimensional $C^*$-algebra of stable
rank one admits a unital embedding of the Jiang--Su algebra.
\end{mainthm}

Neither separability nor nuclearity is required. Even for nuclear
$A$, the existence of such an embedding does not imply that $A$
absorbs $\JS$, as the example following Theorem~\ref{mainA} shows.

\subsection{The tensor product theorem}
Tensoring a simple tracially
$\JS$-stable algebra with a simple algebra preserves tracial
$\JS$-stability \cite[Theorem~5.1]{AGJP}, \cite[Proposition~3.7]{CLS}.
Seth and Vilalta \cite[Theorem~B]{SV} proved pureness of $A\otimes B$
when $A$ is simple and pure and $B$ is a unital separable ASH-algebra.
For a simple separable nuclear first factor, divisibility alone
suffices. In fact, we can allow a fixed factor of $m+1$ in the
upper bound in \eqref{eq:division} and test that bound on compactly
contained approximations to $x$.

We use the formulation in \cite[Definition~7.3.4]{APT} and
\cite[Section~5]{CETW}. For $m\in\N\cup\{0\}$ we say that $\Cu(A)$ is
\emph{$m$-almost divisible} if for every $x'\ll x$ and $n\in\N$
there exists $z\in\Cu(A)$ with
\beq\label{mad}
 nz\le x,\qquad x'\le(m+1)(n+1)z .
\eneq
The case $m=0$ is almost divisibility. We recall tracial
$\JS$-stability in Section~\ref{tracialdef}.

\begin{mainthm}\label{mainD}
Let $A$ be a simple separable nuclear $C^*$-algebra with
$m$-almost divisible $\Cu(A)$ for some $m\in\N\cup\{0\}$.
Let $B$ be simple and non-elementary. Then $A\otimes B$ is pure
and tracially $\JS$-stable, and has strict comparison.
If $B$ is separable, then $A\otimes B$ is tracially approximately
divisible in the sense of \cite[Definition~5.2]{FL}.
If $B$ is separable and nuclear, then $A\otimes B$ is $\JS$-stable.
\end{mainthm}

The second factor in the first assertion may be nonexact and
nonseparable. We use comparison by nonzero densely finite lower
semicontinuous $2$-quasitraces. In their absence, strict comparison
means that every nonzero positive element of the stabilization
dominates every positive element there (Section~\ref{func}).
For separable nuclear $B$, absorption follows from tracial
$\JS$-stability by \cite[Theorem~A]{CLS}, or from pureness by
\cite[Theorem~B]{EHSSTW}. Theorem~\ref{mainA} follows by taking
$m=0$ and applying Theorem~\ref{mainB}.

\ifdim\dimexpr\pagegoal-\pagetotal\relax<12\baselineskip\newpage\fi
\subsection{Dichotomy of finiteness}
Let $A$ and $B$ be simple non-elementary $C^*$-algebras.
If $A\otimes B$ is not purely infinite, both factors are stably
finite, as is the product if it is exact
\cite[Corollary~3.11(i)--(ii)]{BK}. For $B\otimes\JS$, stable
finiteness in the absence of pure infiniteness follows from
\cite[Theorem~3.1]{GJS} and $\JS\otimes\JS\cong\JS$. In this case,
if $B$ is unital, R{\o}rdam's theorem \cite[Theorem~6.7]{R04}
gives stable rank one for $B\otimes\JS$. The same dichotomy
holds for separable simple tracially approximately divisible
algebras \cite[Corollary~6.5]{FLL}.

If $A$ is separable, nuclear and of stable rank one,
Theorem~\ref{thm:dichotomy} gives
\beq\nonumber
\begin{cases}
 A\otimes B\text{ has stable rank one} & \text{if }B\text{ is stably finite},\\
 A\otimes B\text{ is purely infinite} & \text{otherwise}.
\end{cases}
\eneq
Neither algebra needs a unit, and $B$ need be neither separable
nor exact.

Applying Theorem~\ref{thm:dichotomy} twice removes the stable rank
hypothesis. If one factor is nuclear, the product is stably finite
when both factors are stably finite and purely infinite otherwise
(Corollary~\ref{cor:BR}). This also follows from
\cite[Corollary~3.11]{BK} and answers Blackadar and R{\o}rdam's
Question~5.5(i) \cite{BRqt} affirmatively. Exactness of one factor
does not suffice, even when both have stable rank one
(Remark~\ref{rem:exact-factor}).

\subsection{Uniform property \texorpdfstring{$\Gamma$}{Gamma} and uniform McDuffness}
Theorem~\ref{thm:gamma}, used in the proof of Theorem~\ref{mainD},
addresses the following question.

\begin{question}[Castillejos--Evington--Tikuisis--White, {\cite[Question~C]{CETW}}]\label{q:gamma}
Let $A$ be a separable nuclear $C^*$-algebra with no nonzero
finite-dimensional representations and with nonempty weak$^*$
compact tracial state space. Must $A$ have uniform property $\Gamma$?
\end{question}
\noindent\textbf{Answer in stable rank one.} Yes, if $A$ is simple
and has stable rank one. In fact, $A$ has uniform property $\Gamma$
and is uniformly McDuff. Indeed, Theorem~\ref{mainB} gives almost
divisibility of $\Cu(A)$, so Theorem~\ref{thm:gamma} applies.

More generally, under the hypotheses of Question~\ref{q:gamma},
$m$-almost divisibility of $\Cu(A)$ for any finite $m$ suffices
for both conclusions, even without simplicity or a unit.
Toms \cite[Theorem~1]{TomsGamma} gave a negative answer to the
unrestricted question.

Under the hypotheses of Theorem~\ref{thm:gamma}, the uniform tracial
completion of $A$ has real rank zero and stable rank one
(Corollary~\ref{cor:tracial-ranks}).

\subsection{Main ideas of the proofs}
\emph{Division and embedding.}
Given $r'\ll r$ and $a\ne0$ in a simple Cuntz semigroup, choose
$r'\ll r_0\ll r$ with $r_0\le Na$. Using (O5) and distributivity
of addition over binary infima, Lemma~\ref{lem:sequence} gives
$a=z_0\gg z_1\gg\cdots\gg z_{N-1}$ with
$\sum_{i=1}^{N-1}z_i\le r_0$ and $r'\le\sum_{i=0}^{N-1}z_i$.
Let $s$ be the sum of the terms $z_n,z_{2n},\ldots$,
and let $c$ be the sum obtained by omitting the first selected
term. Then $c\ll s$, $ns\le r$, $s\le c+a$ and $r'\le ns+na$
(Proposition~\ref{prop:local}). By (O5) we can retain $nc$ and
repeat the construction on a remainder. For any prescribed $h\ne0$ we choose the
successive errors so that their partial sums are bounded by $h$,
obtaining a single divisor $d$ with $nd\le r\le nd+h$
(Proposition~\ref{prop:global}).

Weak cancellation lets us reserve enough of the divisor to dominate
the error (Theorem~\ref{thm:abstract}). This proves Theorem~\ref{mainB}
after separable reduction. For Theorem~\ref{mainC}, we refine divisors
of the unit while retaining a prescribed part of the previous divisor
(Lemma~\ref{lem:refining}). Taking suprema gives a unit-preserving
morphism $\Cu(\JS)\to\Cu(A)$, which Robert's theorem \cite{Robert}
realizes by a homomorphism.

\smallskip\noindent
\emph{Comparison and absorption.}
Theorem~\ref{unperf} gives real rank zero and an unperforated Cuntz
semigroup for a family of sequence quotients. In Section~\ref{ext}
we measure errors by tensoring with positive elements of $B$.
Unperforation removes a common multiple in the quotient, and a
part of the target reserved in advance absorbs the lifting error.
This gives comparison of external products without exactness
(Theorem~\ref{thm:external}).

In Section~\ref{direct} we measure errors by quasitracial ranks.
Real rank zero supplies projections for the splitting theorem of
\cite{Split}, yielding uniform McDuffness under the hypotheses of
Theorem~\ref{thm:gamma}. In the tracial case of Theorem~\ref{mainD},
we apply this result on a full hereditary subalgebra with compact
tracial state space. The resulting approximately central order zero
maps have small tracial defect. Comparison of external products
then gives the required Cuntz comparison of the defect in the
tensor product (Proposition~\ref{pass}).

\section{Preliminaries on the Cuntz semigroup}\label{pre}
Throughout, simple algebras are nonzero, $\N=\{1,2,\ldots\}$, and
$\opK$ is the algebra of compact operators on a separable
infinite-dimensional Hilbert space. We fix an identification
$\opK\otimes\opK\cong\opK$. We sometimes write $\Min$ to emphasize
the use of the minimal tensor product when neither factor is nuclear.

\subsection{Classes and cutdowns}
For positive elements $a,b$ of $C\otimes\opK$, write $a\precsim b$
if $v_i^*bv_i\to a$ in norm for a sequence $(v_i)$ in $C\otimes\opK$.
Mutual subequivalence defines Cuntz equivalence. The Cuntz semigroup
$\Cu(C)$ consists of the resulting classes $[a]$, ordered by
subequivalence, with addition given by orthogonal direct sum.
For $a\in M_r(C)_+$ and $b\in M_s(C)_+$ we may take
$v_i\in M_{s,r}(C)$ by compression. Write $\Her(a)$ for the
hereditary subalgebra generated by $a$. Then $[b]\le[a]$ for
$b\in\Her(a)_+$, and $[a]=\sup_j[(a-1/j)_+]$. Moreover,
$x\ll[a]$ precisely when $x\le[(a-\epsilon)_+]$ for some
$\epsilon>0$ \cite[Section~2]{APRT}. In particular, projection
classes are compact.

We use the usual perturbation and cutdown lemmas for positive elements
\cite{R92,APT}. If $a\le b+\alpha1$, then $(a-\beta)_+\precsim b$
for $\beta>\alpha$. If $a\precsim b$ then for each $\epsilon>0$
there is $v$ with $v^*v=(a-\epsilon)_+$ and
$vv^*\in\Her(b)$, in the appropriate matrix corners.
Also $[v^*v]=[vv^*]$, $[a+b]\le[a]+[b]$, with equality when $ab=0$.
For arbitrary $v,w$, the estimate
$(v+w)^*(v+w)\le 2v^*v+2w^*w$ gives
$[|v+w|]\le[|v|]+[|w|]$.

A generalized $\Cu$-morphism preserves zero, addition, order and
increasing sequential suprema. A $\Cu$-morphism also preserves
$\ll$. The product $[a]\otimes[b]=[a\otimes b]$ defines a
generalized $\Cu$-morphism in each variable \cite[Section~6.4]{APT}.
For $b\in(B\otimes\opK)_+$ write
$\rho_b\colon\Cu(A)\to\Cu(A\Min B)$, $x\mapsto x\otimes[b]$.
For a positive contraction $b\in B$ this map is induced by
$a\mapsto a\otimes b$.

\subsection{Order structure}
In a positively ordered abelian monoid, $u\ll v$ (or $v\gg u$)
means that whenever $v\le\sup_j v_j$ for an increasing sequence,
$u\le v_j$ for some $j$. We call $u$ \emph{compact} if $u\ll u$.
In a $\Cu$-semigroup, increasing sequences have suprema (O1),
every element is the supremum of a rapidly increasing sequence
$x_i\ll x_{i+1}$ (O2), and addition preserves $\ll$ (O3) and
increasing sequential suprema (O4). If $x=\sup_i x_i$ as in (O2)
and $y_1,\ldots,y_k\ll x$, then $y_j\ll x_i\ll x$ for all $j$
and all sufficiently large $i$.

We use almost algebraic order (O5) in Sections~\ref{sec:finite}
and~\ref{sec:global}. For Cuntz semigroups of $C^*$-algebras we
also use its stronger form (O5$^+$) and the following consequence
of almost Riesz decomposition \cite{APT,TV}.
\begin{itemize}
\item[(O5)] If $u'\ll u\le v$, there exists $w$ with
$u'+w\le v\le u+w$.
\item[(O5$^+$)] If $a'\ll a$, $b'\ll b$ and $a+b\le y$, there is $r$ with
$a'+r\le y\le a+r$ and $b'\le r$.
\item[(O6)] If $a'\ll a\le b+c$, there is $d\le a,c$ such that
$a'\le b+d$.
\end{itemize}
Taking $b=b'=0$ in (O5$^+$) gives (O5). We use interpolation
$u'\ll u''\ll u$ whenever $u'\ll u$, and the following consequence
of (O2) and (O4) for $n\in\N$.
\beq\label{eq:cut}
 p\ll q+nv\quad\Longrightarrow\quad
 p\leq q+nv'\ \text{for some }v'\ll v .
\eneq

Two further properties used below are weak cancellation
\beq\label{eq:wc}
              u+w\ll v+w\quad\Longrightarrow\quad u\ll v
\eneq
and the existence of binary infima satisfying
\beq\label{eq:meet}
          (u+w)\wedge(v+w)=(u\wedge v)+w .
\eneq
We write $\infty a=\sup_{n\geq1}na$. An element $a$ is \emph{full}
if $v\leq\infty a$ for every $v\in S$. The semigroup is simple if
each nonzero element is full.

\begin{theorem}[Structure of the Cuntz semigroup]\label{thm:structure}
For every $C^*$-algebra $A$, $\Cu(A)$ satisfies \textup{(O1)--(O5)}.
A $^*$-homomorphism induces an additive, order-preserving map on
Cuntz semigroups preserving zero, increasing suprema and $\ll$.
If $A$ is simple, $\Cu(A)$ is simple. If $A$ has stable rank one,
then \eqref{eq:wc} holds. If in addition $A$ is separable, binary
infima exist and satisfy \eqref{eq:meet}.
\end{theorem}

These are the standard structure theorems of Coward, Elliott and
Ivanescu \cite{CEI}, R{\o}rdam and Winter
\cite[Theorem~4.3 and Lemma~7.1]{RW}, and Antoine, Perera, Robert
and Thiel \cite[Sections~2.2--2.7 and Theorem~3.8]{APRT}.
In particular, simplicity follows from the ideal correspondence.
Recall that stable rank one means that the invertible elements are
dense in the unitization, with the algebra itself used in the unital
case.

Thus for $u\ne0$ and $v'\ll v$ in the Cuntz semigroup of a simple
algebra, $v'\le Lu$ for some $L\in\N$. A full hereditary inclusion
of $\sigma$-unital algebras induces a $\Cu$-isomorphism and hence
preserves $m$-almost divisibility.
\subsection{Divisibility and comparison}
For a unital algebra $A$, let $W(A)$ denote the subsemigroup of
$\Cu(A)$ consisting of classes represented in finite matrices
over $A$. Winter's original definition of $m$-almost divisibility
\cite[Definition~2.5(i)]{Winter} asks, for each
$x\in W(A)$ and $n\ge1$, for a class $z\in W(A)$ with
$nz\le x\le(m+1)(n+1)z$. In \eqref{mad} one works in $\Cu(A)$ and
tests the upper bound on $x'\ll x$. If $A$ is unital of stable
rank one, $W(A)$ is hereditary in $\Cu(A)$
\cite[Lemma~2.10]{ABP}. Thus \eqref{eq:division} implies Winter's
condition with $m=0$ whenever Theorem~\ref{mainB} applies.

We write $s\sd t$ and say that $s$ is \emph{stably dominated} by
$t$ if $(k+1)s\le kt$ for some $k\in\N$. A semigroup is
\emph{almost unperforated} if $s\sd t$ implies $s\le t$.
R{\o}rdam \cite[Theorem~4.5]{R04} proved almost unperforation for
$\JS$-stable algebras. Winter \cite{Winter} combined almost
unperforation and almost divisibility in the notion of pureness.

Under strict comparison, Robert's argument in
\cite[Proposition~5.2]{CETW}, communicated by Thiel, removes a
finite loss in divisibility for simple separable unital non-elementary
stably finite algebras whose $2$-quasitraces are traces. Antoine,
Perera, Thiel and Vilalta \cite[Theorem~5.7]{APTV} showed that
finite comparison and divisibility constants suffice for pureness.
Thiel \cite[Corollary~2.5]{Thiel} proved that strict comparison by
traces implies pureness for simple unital non-elementary algebras.

\subsection{Small nonzero classes}
\begin{lemma}[Nonzero classes below a given class]\label{smallclass}
Let $A$ be a nonzero $C^*$-algebra with $m$-almost divisible
$\Cu(A)$ for some $m\in\N\cup\{0\}$. For every
$0\ne x\in\Cu(A)$ and $n\ge1$ there is a nonzero $a\in\Cu(A)$
with $na\le x$. In particular, $A$ cannot be elementary.
\end{lemma}
\begin{proof}
Write $x$ as the supremum of a rapidly increasing sequence and
choose a nonzero term $u$. Then $u\ll x$, so $m$-almost divisibility gives
$na\le x$ and $0\ne u\le(m+1)(n+1)a$. Thus $a\ne0$.
If $A$ were elementary, taking $x$ to be the class of a rank-one projection
and $n=2$ would give $2a\le1$ for a nonzero element of
$\Cu(A)\cong\{0,1,2,\ldots,\infty\}$, a contradiction.
\end{proof}

A completely positive contractive (c.p.c.) map has \emph{order zero} if it preserves orthogonality
of positive elements.

\begin{lemma}[Glimm's lemma, {\cite[Proposition~3.10]{RR}}]\label{lem:small}
Let $A$ be a simple, non-elementary $C^*$-algebra and let $n\in\N$.
For every nonzero $a\in(A\otimes\opK)_+$ there is a norm-one c.p.c.\
order zero map $\phi\colon M_n\to\Her(a)$. In particular, for every
nonzero $x\in\Cu(A)$ there is a nonzero $y\in\Cu(A)$ with $ny\leq x$.
\end{lemma}

\subsection{Functionals and stable domination}\label{func}
A functional on a Cuntz semigroup is an additive order preserving map to $[0,\infty]$
preserving zero and increasing sequential suprema. We write
$\rk x(\lambda)=\lambda(x)$. A functional is densely finite if it
is finite on every class compactly contained in some class. For a simple
algebra finiteness on one nonzero class suffices, by fullness.
Let $\Fin(C)$ denote the set of nonzero densely finite functionals on
$\Cu(C)$. If $C$ is simple, each such functional is strictly positive
on nonzero classes.
By Elliott, Robert and Santiago \cite[Proposition 4.2 and Theorem 4.4]{ERS},
functionals correspond to lower semicontinuous $2$-quasitraces
by $\lambda([a])=d_\tau(a)=\lim_{j\to\infty}\tau(a^{1/j})$,
with the usual extensions to the stabilization.
We use unnormalized matrix extensions throughout.

For simple $C$, \emph{strict comparison} means that $s\le t$ whenever
$0\ne t\in\Cu(C)$ and $\lambda(s)<\lambda(t)$ for all $\lambda\in\Fin(C)$.
When $\Fin(C)=\varnothing$, this says that every nonzero class
dominates every class. In particular it holds for simple purely
infinite $C$, for which $\Cu(C)=\{0,\infty\}$. The condition
$t\ne0$ is essential in this case.

Write $T(D)$ for the tracial state space and $\QT(D)$ for the
lower semicontinuous $2$-quasitraces of norm one on a $C^*$-algebra $D$,
with pointwise convergence on
positive elements in all finite matrix sizes. Here the norm is the
supremum on positive contractions in $D$. For a strictly positive
contraction $h$, this norm equals $d_\tau(h)$, since $[b]\le[h]$
for $b\in D_+$ and $\tau(h^{1/j})\to d_\tau(h)$.

\begin{lemma}\label{trace}
Let $C$ be a $C^*$-algebra and let $s,t\in\Cu(C)$ with
$t$ full. Write $\Fin(C)$ for the nonzero densely finite functionals
on $\Cu(C)$. If
$\lambda(s)<\lambda(t)$ for all $\lambda\in\Fin(C)$, then $s'\sd t$
for every $s'\ll s$. This includes the case $\Fin(C)=\varnothing$.
\end{lemma}
\begin{proof}
We use the stable domination criterion of Ortega, Perera and
R{\o}rdam \cite[Proposition 2.1]{OPR}. It suffices to have $s'\le Lt$
for some integer $L$, since $s\le\sup_n nt$ by fullness, and $f(s')<1$
for every additive order preserving map $f$ to $[0,\infty]$ normalized
by $f(t)=1$. Such maps need not preserve suprema. Put
\beq\nonumber
 \lambda(v)=\sup_{w\ll v} f(w).
\eneq
This is a functional. Indeed, for rapidly increasing approximations
$v_i,w_i$ to $v,w$, the sums $v_i+w_i$ form such an approximation
to $v+w$, so additivity follows by taking suprema. For
$v=\sup_i u_i$ with $(u_i)$ increasing, interpolate $r\ll r'\ll v$
to obtain $r\ll u_i$ for some $i$. This proves preservation of
suprema. Since $\lambda(t)\le1$ and every $u\ll v$ satisfies
$u\le nt$ for some $n$, the functional is densely finite.
If it vanishes then $f(s')\le\lambda(s)=0$. Otherwise
$f(s')\le\lambda(s)<\lambda(t)\le1$. If there is no such $f$, the second
condition of the criterion is vacuous.
\end{proof}

\section{Finite approximation of divisors}\label{sec:finite}

The aim of this section is to divide a class $r$ by $n$, with a
prescribed bound on the error for a single approximation $r'\ll r$.
In Proposition~\ref{prop:local} we construct the divisor $s$ as
a finite sum. Removing its first summand leaves a class $c\ll s$
with $s\le c+a$, where $a$ is the prescribed error class.
This allows us to apply (O5) to
$nc\ll ns\le r$ in Section~\ref{sec:global}.

Throughout this section $S$ is a $\Cu$-semigroup satisfying
\textup{(O5)} with binary infima satisfying \eqref{eq:meet}.
Neither simplicity nor weak cancellation is needed here.

\begin{lemma}\label{lem:meet}
In a $\Cu$-semigroup with binary infima satisfying \eqref{eq:meet},
if $N\in\N$ and $v\leq Na$, then $v\leq N(v\wedge a)$. If the semigroup is
simple, the meet of two nonzero elements is nonzero.
\end{lemma}
\begin{proof}
Repeated use of \eqref{eq:meet} gives the following expansion
(see also \cite[Remark~3.9]{APRT}).
\beq\nonumber
N(v\wedge a)
=\bigwedge_{(x_1,\ldots,x_N)\in\{v,a\}^N}
       (x_1+\cdots+x_N)
       =\bigwedge_{j=0}^{N}\bigl(jv+(N-j)a\bigr).
\eneq
The term at $j=0$ dominates $v$ by hypothesis, and every other
term contains a copy of $v$. For the second assertion, let $u,a$
be nonzero and choose $0\ne v\ll u$. Fullness gives $v\leq Na$ for
some $N$. Thus $0\ne v\leq N(v\wedge a)\leq N(u\wedge a)$.
\end{proof}

\begin{lemma}[A decreasing sequence of classes]\label{lem:sequence}
Let $S$ be a $\Cu$-semigroup satisfying
\textup{(O5)} with binary infima satisfying \eqref{eq:meet}.
Suppose $r'\ll r\leq Na$, where $N\geq1$. There exist
$z_0,\ldots,z_{N-1}$ in $S$ such that
\beq\label{eq:chain}
 z_0=a,\quad z_{i+1}\ll z_i\quad(0\leq i<N-1),\quad
 \sum_{i=1}^{N-1}z_i\leq r,\quad r'\leq\sum_{i=0}^{N-1}z_i .
\eneq
\end{lemma}
\begin{proof}
We argue by induction on $N$, allowing $a=0$. For $N=1$, take
$z_0=a$ and interpret the empty sum as zero. Suppose $N\geq2$ and
choose $r'\ll r''\ll r$. Put $b=r\wedge a$. Lemma~\ref{lem:meet} gives $r\leq Nb$.
Since $r''\ll r\leq Nb$, we can apply \eqref{eq:cut} with $q=0$
to choose $z_1\ll b$ such that $r''\leq Nz_1$.
Apply (O5) to $z_1\ll b\leq r$
to obtain $w$ such that
\beq\nonumber
                        z_1+w\leq r\leq b+w .
\eneq
For the induction step we need a class that can be added to $z_1$
inside $r$ and is bounded by $(N-1)z_1$. Set
\beq\nonumber
                         v=w\wedge((N-1)z_1).
\eneq
We have $r''\ll r\leq b+w\leq a+w$ and
$r''\leq Nz_1\leq a+(N-1)z_1$. Consequently,
\beq\nonumber
 r''\leq(a+w)\wedge\big(a+(N-1)z_1\big)=a+v .
\eneq
Since $r'\ll r''\leq a+v$, \eqref{eq:cut} gives $v'\ll v$ with $r'\leq a+v'$.
Apply the induction hypothesis to $v'\ll v\leq(N-1)z_1$,
with initial term $z_1$. This gives the rest of the sequence and
\beq\nonumber
       \sum_{i=2}^{N-1}z_i\leq v,\qquad
       v'\leq\sum_{i=1}^{N-1}z_i .
\eneq
Now $z_1\ll b\leq a$ and $z_1+v\leq z_1+w\leq r$. Together with
$r'\leq a+v'$ these inequalities prove \eqref{eq:chain}.
\end{proof}

\begin{proposition}[Division of a cutdown]\label{prop:local}
Let $S$ be a $\Cu$-semigroup satisfying
\textup{(O5)} with binary infima satisfying \eqref{eq:meet}.
Let $r',r,a\in S$ satisfy
$r'\ll r\leq\infty a$ and let $n\geq1$. There are $c,s\in S$ with
\beq\label{eq:local}
 c\ll s,\qquad ns\leq r,\qquad s\leq c+a,\qquad r'\leq ns+na .
\eneq
\end{proposition}
\begin{proof}
Choose $r'\ll r_0\ll r$. Since $r_0\ll\infty a$, there exists $N$
such that $r_0\leq Na$. Applying Lemma~\ref{lem:sequence} to
$r'\ll r_0\leq Na$, we obtain $z_0,\ldots,z_{N-1}$ in $S$ such that
\beq\nonumber
 z_0=a,\quad z_{i+1}\ll z_i\quad(0\leq i<N-1),
 \quad
 \sum_{i=1}^{N-1}z_i\leq r_0,\quad r'\leq\sum_{i=0}^{N-1}z_i .
\eneq

Put $z_i=0$ for $i\geq N$. For each $i\geq0$ define
\beq\nonumber
                  s_i=\sum_{j\geq0}z_{jn+i}.
\eneq
Only finitely many terms are nonzero. Since $z_{k+1}\ll z_k$ also
holds for the extended sequence, (O3) gives $s_{i+1}\ll s_i$.
Set
\beq\nonumber
 s=s_n=\sum_{j\geq1}z_{jn},\qquad
 c=s_{2n}=\sum_{j\geq2}z_{jn}.
\eneq
Then $c\ll s$ and $s=z_n+c\leq a+c$. Each $s_i$ with
$1\leq i\leq n$ dominates $s_n$. Every positive integer occurs
exactly once as $jn+i$ with $j\geq0$ and $1\leq i\leq n$. Hence
\beq\nonumber
 ns=ns_n\leq\sum_{i=1}^n s_i=\sum_{k\geq1}z_k\leq r_0\leq r.
\eneq
For the upper estimate, group the terms into blocks starting at
indices $jn$. The first term dominates each of the $n$ terms
in its block, so
\beq\nonumber
 r'\leq\sum_{k\geq0}z_k=\sum_{j\geq0}\sum_{k=jn}^{jn+n-1}z_k
       \leq n\sum_{j\geq0}z_{jn}=na+ns.
\eneq
\end{proof}

The estimate $r'\leq ns+na$ in \eqref{eq:local} gives an upper bound for $r$
when $r'=r$ is compact. For the passage to an arbitrary class, the
useful additional information is $c\ll s\leq c+a$. It allows us
to separate $nc$ from $r$ by (O5) at a cost bounded by $na$.

\section{Almost divisibility in stable rank one}\label{sec:global}

Throughout this section $S$ is a simple $\Cu$-semigroup satisfying
\textup{(O5)} and admitting binary infima satisfying \eqref{eq:meet}.
We also assume that
\beq\label{eq:small}
 \text{for every }0\ne h\in S\text{ and }n\geq1
 \text{ there exists }0\ne b\in S\text{ with }nb\leq h .
\eneq
First we construct one divisor that works for every cutdown of a
given class. Weak cancellation will enter in the next theorem.

\begin{proposition}[Division with a prescribed error]\label{prop:global}
Let $S$ be a simple $\Cu$-semigroup satisfying \textup{(O5)}
and \eqref{eq:small}, with binary infima satisfying \eqref{eq:meet}.
For $r,h\in S$ with $h\ne0$ and $n\in\N$, there exists $d\in S$
such that
\beq\label{eq:global}
                          nd\leq r\leq nd+h .
\eneq
\end{proposition}
\begin{proof}
Set $a_0=h$ and choose nonzero $a_i$ recursively using
\eqref{eq:small} so that $(2n+1)a_i\leq a_{i-1}$ for $i\geq1$.
Starting with $a_0=h$ and using $2na_i+a_i\leq a_{i-1}$
at each step, we obtain by induction
\beq\label{eq:error}
                 2n\sum_{j=1}^i a_j+a_i\leq h
                 \qquad (i\geq1).
\eneq
Choose a sequence $(r_i)_{i\geq1}$ with $r_i\ll r_{i+1}$ and $\sup_i r_i=r$.

\proofstep{Claim}
Put $E_0=0$ and $E_i=n\sum_{j=1}^i a_j$ for $i\geq1$.
There exist an increasing sequence $(d_i)_{i\geq0}$ in $S$ and a
sequence of remainders $(w_i)_{i\geq0}$ in $S$, with $d_0=0$ and
$w_0=r$, such that
\beq\label{eq:invariant}
 nd_i+w_i\leq r\leq nd_i+w_i+E_i\qquad(i\geq0)
\eneq
and $r_i\leq nd_i+h$ for every $i\geq1$.

\proofstep{Proof of the claim}
For $i=0$ both inequalities in \eqref{eq:invariant} are equalities.
Fix $i\geq1$ and suppose that the construction has been carried out
through stage $i-1$. In particular,
\beq\label{eq:invariant-2}
 nd_{i-1}+w_{i-1}\leq r\leq nd_{i-1}+w_{i-1}+E_{i-1}.
\eneq
Since $r_i\ll r\leq nd_{i-1}+E_{i-1}+w_{i-1}$, we may apply
\eqref{eq:cut} with $q=nd_{i-1}+E_{i-1}$ and multiplier one
to obtain $q_i\ll w_{i-1}$ with
\beq\label{eq:q}
               r_i\leq nd_{i-1}+q_i+E_{i-1}.
\eneq
By simplicity $w_{i-1}\leq\infty a_i$. Apply
Proposition~\ref{prop:local} to $q_i\ll w_{i-1}$ with $a_i$ and $n$.
We obtain $c_i,s_i$ satisfying
\beq\label{261221-2}
c_i\ll s_i,\qquad
       ns_i\leq w_{i-1},\qquad s_i\leq c_i+a_i,\qquad
       q_i\leq ns_i+na_i .
\eneq
Apply (O5) to $nc_i\ll ns_i\leq w_{i-1}$ to find $w_i$ satisfying
\beq\label{261221-1}
          nc_i+w_i\leq w_{i-1}\leq ns_i+w_i
                    \leq nc_i+na_i+w_i .
\eneq
Set $d_i=d_{i-1}+c_i$, so that $d_{i-1}\leq d_i$.
Combining \eqref{eq:invariant-2} and \eqref{261221-1}, we obtain
\beq\nonumber
\begin{aligned}
 nd_i+w_i &= nd_{i-1}+nc_i+w_i\leq nd_{i-1}+w_{i-1}\leq r,\\
 r &\leq nd_{i-1}+w_{i-1}+E_{i-1}\\
   &\leq nd_{i-1}+nc_i+na_i+w_i+E_{i-1}=nd_i+w_i+E_i .
\end{aligned}
\eneq
This proves \eqref{eq:invariant} at stage $i$. By \eqref{eq:q} and
\eqref{261221-2},
\beq\nonumber
\begin{aligned}
 r_i &\leq nd_{i-1}+q_i+E_{i-1}\\
     &\leq nd_{i-1}+ns_i+na_i+E_{i-1}\\
     &\leq nd_i+2na_i+E_{i-1}\leq nd_i+h,
\end{aligned}
\eneq
where the last inequality follows from
$E_{i-1}+2na_i\leq 2n\sum_{j=1}^i a_j\leq h$ by \eqref{eq:error}.
This proves the claim.

Let $d=\sup_i d_i$. By (O4) and \eqref{eq:invariant},
$nd=\sup_i nd_i\leq r$. Since $r_i\leq nd_i+h\leq nd+h$ for every
$i\geq1$, we also have $r=\sup_i r_i\leq nd+h$.
\end{proof}

The bound $h$ in \eqref{eq:global} is fixed before $d$ is chosen.
To deduce \eqref{eq:division}, we need an error which is itself
dominated by the divisor. We first set aside part of a preliminary
divisor $y$ and use weak cancellation to control the error by that
part. The last assertion records how much of $y$ we may retain.

\begin{theorem}[Controlled division]\label{thm:abstract}
Let $S$ be a simple $\Cu$-semigroup satisfying \textup{(O5)},
weak cancellation and \eqref{eq:small}. Suppose that binary infima
exist in $S$ and satisfy \eqref{eq:meet}. For every
$x,t\in S\setminus\{0\}$ and $n,m\in\N$ there are $z,e\in S$ with
$nz\leq x\leq nz+e$, $0\ne e\ll t$ and $me\ll z$.
Moreover, if $y_0\ll y$ and $ny\leq x$, then $z$ and $e$ can be
chosen to satisfy the additional inequality $y_0\leq z+e$.
\end{theorem}
\begin{proof}
Fix $y_0\ll y$ with $ny\le x$. If $y=0$ or no pair is prescribed,
take $y_0=0$ and choose $y\ne0$ with $ny\le x$ by \eqref{eq:small}.
The meet
$y\wedge t$ is nonzero by Lemma~\ref{lem:meet}. Set $K=2nm+2$
and choose $b\ne0$ with $Kb\leq y\wedge t$. Take $0\ne a\ll b$.
By (O3), $Ka\ll Kb\leq y\wedge t$. Since both $Ka$ and $y_0$
are way below $y$, a rapidly increasing approximation to $y$ gives
$y'$ with
\beq\nonumber
                    Ka\ll y'\ll y,\qquad y_0\le y',\qquad Ka\ll t .
\eneq
Since $a$ is nonzero, simplicity gives $y\leq\infty a$.
Apply Proposition~\ref{prop:local} to $y'\ll y$ with $a$ and
\emph{multiplier one}. This gives
\beq\nonumber
            c\ll s\leq y,\qquad s\leq c+a,\qquad y'\leq s+a .
\eneq
In particular,
\beq\nonumber
             2nma+2a=Ka\ll y'\leq s+a\leq c+2a .
\eneq
Thus $2nma+2a\ll c+2a$. Weak cancellation gives
\beq\label{eq:reserve}
                              2nma\ll c .
\eneq
Using multiplier one avoids dividing an inequality of multiples by $n$.

Since $nc\ll ns\leq ny\leq x$, (O5) gives $r$ with
\beq\nonumber
                       nc+r\leq x\leq ns+r .
\eneq
By Proposition~\ref{prop:global}, choose $d$ with
$nd\leq r\leq nd+na$. Set $z=c+d$ and $e=2na$. Then
\beq\nonumber
 \begin{aligned}
 nz&=nc+nd\leq nc+r\leq x,\\
 x&\leq ns+r\leq n(c+a)+nd+na=nz+e .
 \end{aligned}
\eneq
Finally, $0\ne e\leq Ka\ll t$ and $me=2nma\ll c\leq z$
by \eqref{eq:reserve}. The additional estimate follows from
$y_0\le y'\le s+a\le c+2a\le z+e$.
\end{proof}

To apply Theorem~\ref{thm:abstract} we use the existence of binary
infima in the separable case. The next lemma allows us to pass to
that case.

\begin{lemma}[Separable reduction]\label{lem:hull}
Let $A$ be a simple non-elementary $C^*$-algebra of stable rank
one. Every countable subset of $A$ lies in a separable simple
non-elementary $C^*$-subalgebra of stable rank one.
\end{lemma}
\begin{proof}
By Blackadar \cite[II.8.5.4 and II.8.5.6]{Bla06}, stable rank one
and simplicity are separably inheritable (see also \cite[2.2]{Bla78}
for simplicity). By Thiel and Vilalta \cite[Example~3.2]{TVNS},
a simple $C^*$-algebra is non-elementary exactly when it is nowhere
scattered. Nowhere scatteredness is separably inheritable by
\cite[Propositions~4.6 and~4.11]{TVNS}. Apply Blackadar's result on
conjunctions of separably inheritable properties
\cite[II.8.5.3]{Bla06} to these three properties, starting with the
separable subalgebra generated by the given set and one nonzero
element of $A$.
\end{proof}

\phantomsection\label{proofB}
\begin{proof}[Proof of Theorem~\ref{mainB}]
Let $A$ be a simple non-elementary $C^*$-algebra of stable rank one.
Fix $x\in\Cu(A)$ and $n\in\N$. If $x=0$, take $z=0$.
Suppose $x\ne0$ and first assume that $A$ is separable.
By Theorem~\ref{thm:structure} and Lemma~\ref{lem:small},
$\Cu(A)$ satisfies the hypotheses of Theorem~\ref{thm:abstract}.
Applying it with $t=x$ and $m=1$ gives $z,e\in\Cu(A)$ with
$nz\leq x\leq nz+e$ and $e\ll z$. Hence $nz\leq x\leq(n+1)z$.

For general $A$, represent $x$ by $a\in(A\otimes\opK)_+$.
Apply Lemma~\ref{lem:hull} to the countably many matrix entries of
$a$ to obtain a separable simple non-elementary subalgebra
$B\subseteq A$ of stable rank one. The finite matrix compressions
of $a$ belong to $B\otimes\opK$ and converge in norm to $a$.
Thus $a\in B\otimes\opK$. By the separable case there exists
$z_B\in\Cu(B)$ with $nz_B\leq[a]_B\leq(n+1)z_B$.
The morphism induced by inclusion sends $[a]_B$ to $x$ and
$z_B$ to a class $z$ satisfying \eqref{eq:division}.
\end{proof}

\section{Embeddings of the Jiang--Su algebra}\label{sec:embedding}

The separate divisions of $[1_A]$ furnished by Theorem~\ref{mainB}
must be made compatible before we can take suprema to define the
image of a noncompact class in $\Cu(\JS)$. The next lemma shows
how to pass from division by $m$ to division by $mk$ while retaining
a prescribed compactly contained part of the previous divisor.

\begin{lemma}[Refinement of divisors]\label{lem:refining}
Let $A$ be a simple unital infinite-dimensional $C^*$-algebra of
stable rank one, and put $u=[1_A]$. Suppose $m,k\in\N$ and
$c,x\in\Cu(A)$ satisfy $0\ne c\ll x$ and $mx\le u$.
Then there exists $y\in\Cu(A)$ such that
\beq\label{eq:refinediv}
 mky\le u\le(mk+1)y,\qquad c\ll(k+1)y .
\eneq
\end{lemma}
\begin{proof}
Suppose first that $A$ is separable and put $M=mk$.
Applying Theorem~\ref{thm:abstract} to $x$, we obtain $z,e\in\Cu(A)$
satisfying
\beq\nonumber
 kz\le x\le kz+e,\qquad 0\ne e,\qquad (k+2)e\ll z .
\eneq
Since $c\ll x\le kz+e$, a rapidly increasing approximation to $z$
gives $z_0\ll z$ with $c\ll kz_0+e$ and $(k+2)e\ll z_0$.
Since $Mz\le mx\le u$, applying Theorem~\ref{thm:abstract} to $u$
with the prescribed pair $z_0\ll z$ and $t=e$, we obtain
$y,f\in\Cu(A)$ satisfying
\beq\nonumber
 My\le u\le My+f,\qquad f\ll e,\qquad f\ll y,\qquad z_0\le y+f .
\eneq
Thus $u\le(M+1)y$. From $(k+2)e\ll z_0\le y+f\le y+e$, weak cancellation
gives $(k+1)e\ll y$. Consequently
\beq\nonumber
 c\ll kz_0+e\le ky+(k+1)e\le(k+1)y ,
\eneq
which proves \eqref{eq:refinediv} in the separable case.

For general $A$, choose representatives $a,b$ of $c,x$ in
$(A\otimes\opK)_+$. Choose $\epsilon>0$ with
$[a]\le[(b-\epsilon)_+]$. Choose sequences $(v_j)$ and $(w_j)$ in $A\otimes\opK$ with
\beq\nonumber
 v_j^*(b-\epsilon)_+v_j\longrightarrow a,\qquad
 w_j^*1_Aw_j\longrightarrow b^{\oplus m}
\eneq
in norm, where $1_A$ is viewed in the first matrix corner.
Apply Lemma~\ref{lem:hull} to $1_A$ and the matrix entries of
$a,b,v_j,w_j$ for all $j$. In the resulting separable
unital subalgebra the two comparisons still hold, so that
$[a]\ll[b]$ and $m[b]\le[1_A]$ there. Apply the separable case
and then the morphism induced by inclusion.
\end{proof}

\phantomsection\label{proofC}
\begin{proof}[Proof of Theorem~\ref{mainC}]
Let $A$ be simple, unital, infinite-dimensional and of stable rank one.
Applying Lemma~\ref{lem:hull} to $\{1_A\}$, we may assume that $A$
is separable. Put $u=[1_A]$. In particular, $0\ne u\ll u$.

\proofstep{Rational multiples}
We choose the denominators $w_i$ so that each positive integer
eventually divides $w_i$. To compensate for the factor $k+1$ in
\eqref{eq:refinediv}, we let $w_i$ grow slightly faster than $m_i$.
For $i\ge1$ set
\beq\nonumber
 m_i=(i-1)!(i+1)!,\qquad w_i=(i!)^2,\qquad k_i=i(i+2).
\eneq
Thus $m_{i+1}=k_i m_i$, $w_{i+1}=(k_i+1)w_i$ and
$m_i/w_i=1+1/i$. We construct $c_i\ll x_i$ with
\beq\label{eq:compatible}
 m_i x_i\le u\le(m_i+1)c_i,\qquad c_i\le(k_i+1)c_{i+1}.
\eneq
Start with $2x_1\le u\le3x_1$ by Theorem~\ref{mainB}, and choose
$c_1\ll x_1$ with $u\le3c_1$ by compactness. Given $c_i,x_i$,
apply Lemma~\ref{lem:refining} with $m=m_i$, $k=k_i$ and take
$x_{i+1}=y$. Since $u\ll u$ and $c_i\ll(k_i+1)y$, a sufficiently
late term $c_{i+1}\ll y$ of a rapidly increasing approximation to
$y$ satisfies both required upper bounds.

For a nonnegative rational $q$ with denominator $b$ in lowest terms, put
\beq\nonumber
 H(q)=\sup_{i\ge b}(q w_i)c_i .
\eneq
For $i\ge b$, $q w_i$ is an integer, and \eqref{eq:compatible}
gives $(q w_i)c_i\le(q w_{i+1})c_{i+1}$. Using a common tail for two
rationals, (O4) gives additivity of $H$. Also
\beq\label{eq:unitbounds}
 H(1)\le u\le H(q)\qquad(q>1),
\eneq
since $w_i\le m_i$ and $q w_i\ge m_i+1$ eventually for $q>1$.
For rationals $0\le q<r$, choose an integer $p>q$ and put $h=p-q$.
Then
\beq\nonumber
 H(q)+H(h)=H(p)\le pu\ll pu\le H(r+h)=H(r)+H(h),
\eneq
where $pu\le pH((r+h)/p)=H(r+h)$ by \eqref{eq:unitbounds}
since $(r+h)/p>1$. Weak cancellation
therefore gives $H(q)\ll H(r)$.

\proofstep{Passing to the Jiang--Su algebra}
For $0<t\le\infty$ set $F(t)=\sup_{q<t}H(q)$ over nonnegative
rationals. By rational approximation and (O4), $F$ is additive
and preserves increasing suprema. Indeed the sums $q+r$ with
$q<s$ and $r<t$ are cofinal below $s+t$. If $s<t$, choose
$s<q<r<t$ to get $F(s)\le H(q)\ll H(r)\le F(t)$.
Moreover $F(1)\le u\le F(1+\epsilon)$ for every $\epsilon>0$.
It follows that $F(t+1)=F(t)+u$ for $t>0$, since
\beq\nonumber
 F(t+1)\le F(t)+u,\qquad F(s)+u\le F(t+1)\quad(0<s<t),
\eneq
where the second inequality uses $u\le F(1+\epsilon)$ with
$s+\epsilon<t$. Now let $s$ increase to $t$.

By \cite[Theorem~7.3]{GP}, $\Cu(\JS)$ consists of compact classes
$\kappa_p$ for $p\in\N\cup\{0\}$ and noncompact classes $\sigma_t$
for $0<t\le\infty$, with $\kappa_1=[1_{\JS}]$.
Define $\alpha(\kappa_p)=pu$ and $\alpha(\sigma_t)=F(t)$.
The identity for $F(t+1)$ gives mixed addition. For $p\in\N$ and
$t>p$ the bounds at one give
\beq\nonumber
 F(p)=pF(1)\le pu\le pF(t/p)=F(t).
\eneq
Thus $F(s)\le pu$ for $s\le p$ and $pu\le F(t)$ for $p<t$.
This proves the mixed order relations, and compactness of $pu$
gives the corresponding way-below relations. Taking $t=p+1$
also gives $\sup_p pu=F(\infty)$. An increasing sequence with
compact supremum attains it. One with noncompact supremum
either has cofinal noncompact terms or ends in an unbounded
sequence of compact terms. Hence $\alpha$ preserves increasing
suprema and is a unit-preserving $\Cu$-morphism.

The Jiang--Su algebra is a unital inductive limit of prime dimension
drop algebras \cite{JS}, which are one-dimensional NCCW complexes
with trivial $K_1$. It has stable rank one \cite{R04}.
Robert's existence theorem \cite[Theorems~1.0.1 and~3.2.2(i)]{Robert}
gives a $^*$-homomorphism $\phi:\JS\to A$ inducing $\alpha$.
Since $[\phi(1_{\JS})]=u$, we have $u+[1_A-\phi(1_{\JS})]=u\ll u$.
Weak cancellation gives $\phi(1_{\JS})=1_A$, and simplicity of $\JS$
gives injectivity.
\end{proof}

\begin{remark}\label{rem:dimensiondrop}
For $m\ge2$, let $Z_{m,m+1}$ denote the dimension drop algebra
of continuous functions $[0,1]\to M_m\otimes M_{m+1}$ with values
at zero and one in $M_m\otimes\C1$ and $\C1\otimes M_{m+1}$,
respectively. Under the hypotheses of Theorem~\ref{mainC},
Theorem~\ref{mainB} and \cite[Proposition~5.1]{RW} also give
unital homomorphisms $Z_{m,m+1}\to A$, since $[1_A]$ admits
the required divisors in $W(A)$. The refinement in
\eqref{eq:refinediv} is what allows us to construct a single
morphism on $\Cu(\JS)$. Composing the embedding of
Theorem~\ref{mainC} with the constant sequence map embeds $\JS$
unitally into $A_\infty=\ell^\infty(A)/c_0(A)$. This construction
does not give a central embedding.
\end{remark}

\ifdim\dimexpr\pagegoal-\pagetotal\relax<14\baselineskip\newpage\fi
\section{Real rank zero and comparison in sequence quotients}\label{quot}
We now turn to the tensor product problem. The standing hypothesis
of stable rank one in the preceding section is no longer needed.
We construct a quotient in which inequalities of the form $kx\le ky$
imply $x\le y$. The ideal defining the quotient must also be small
enough for the comparison to remain useful after lifting. We
describe this ideal first and state Theorem~\ref{unperf} before
developing the tools for its proof.

\subsection{The ideal and the quotient theorem}
Let $\mathcal F$ be a filter on $\N$ containing the cofinite filter.
For the cofinite filter a condition holds on a member of
$\mathcal F$ precisely when it holds eventually. We will also use
free ultrafilters in Section~\ref{direct}.

\begin{proposition}[The ideal of small sequences]\label{ideal}
Let $A$ be a $C^*$-algebra, $S$ a positively ordered abelian monoid
and $\phi:\Cu(A)\to S$ additive, order preserving and zero preserving.
Let $\mathbf s=(s_j)_{j\ge0}$ in $S$ satisfy $2s_{j+1}\le s_j$ for all
$j\ge0$. For a filter $\mathcal F$ on $\N$ containing the cofinite
sets, define $I_{\mathcal F}(\phi,\mathbf s)\subseteq\ell^\infty(A)$ by
\beq\label{test}
 \begin{aligned}
 (z_i)\in I_{\mathcal F}(\phi,\mathbf s)
 \quad\Longleftrightarrow\quad
 &\{i:\phi([(|z_i|-\epsilon)_+])\le s_j\}\in\mathcal F\\
 &\text{for every }\epsilon>0\text{ and }j\ge0.
 \end{aligned}
\eneq
Then $I=I_{\mathcal F}(\phi,\mathbf s)$ is a closed two-sided ideal
of $\ell^\infty(A)$ containing $c_0(A)$.
\end{proposition}

\noindent\emph{Notation.}
We write $I(\phi,\mathbf s)$ for the cofinite filter. In this case
each inequality in \eqref{test} holds for all sufficiently large $i$,
with the threshold allowed to depend on $\epsilon$ and $j$.

In application, the maps in the next theorem come from two constructions. In
Section~\ref{ext} we use $\phi_j([x])=[x\otimes t_j]$ with
$2[t_{j+1}]\le[t_j]$ and $[t_0]\le m_j[t_j]$. In
Section~\ref{direct} we use $\phi_j(a)=2^{-j}\widehat{a}$ on a set
of functionals, with $m_j=2^j$. In both cases the same $m_j$
works for all classes $a$.

\begin{theorem}[Comparison in sequence quotients]\label{unperf}
Let $A$ be a separable $C^*$-algebra with $m$-almost divisible
$\Cu(A)$ for some $m\in\N\cup\{0\}$. Let $h$ be a strictly positive
contraction in $A$ and put $H=[h]$. Let $S$ be a positively ordered
abelian monoid and let $\phi_j:\Cu(A)\to S$ $(j\ge0)$ be additive,
order preserving maps sending zero to zero. Suppose that for each
$j\ge0$ there is an integer $m_j\ge1$ such that
\beq\nonumber
 2\phi_{j+1}(a)\le \phi_j(a),\qquad \phi_0(a)\le m_j\phi_j(a)
 \qquad(a\in\Cu(A)).
\eneq
Apply Proposition~\ref{ideal} with $\phi=\phi_0$ and put
$I=I(\phi_0,(\phi_j(H))_{j\ge0})$.
Then $Q=\ell^\infty(A)/I$ has real rank zero and $\Cu(Q)$ is
unperforated, that is, $kx\le ky$ implies $x\le y$ for all
$x,y\in\Cu(Q)$ and integers $k\ge1$.
\end{theorem}

We prove Proposition~\ref{ideal} first. For Theorem~\ref{unperf}
we need three more facts. We construct divisors with small
projection defects, give a criterion for removing a multiple in a
refinement monoid, and lift a comparison at the cost of a cutdown
from the ideal. A diagonal argument then gives real rank zero and
verifies the criterion for the monoid of projections.
\begin{proof}[Proof of Proposition~\ref{ideal}]
For $j\ge0$ put
\beq\nonumber
 E_j=\{(z_i)\in\ell^\infty(A):
       \{i:\phi([|z_i|])\le s_j\}\in\mathcal F\}.
\eneq
We first show that $I=\bigcap_{j\ge0}\overline{E_j}$, where the
closures are taken in the supremum norm.

Suppose $z=(z_i)\in I$ and fix $\epsilon>0$. Take the polar
decomposition $z_i=u_i|z_i|$ in the bidual $A^{**}$. Although
$u_i$ need not lie in $A$, the element
\beq\nonumber
 y_i=u_i(|z_i|-\epsilon)_+=z_i h_\epsilon(|z_i|),\qquad
 h_\epsilon(t)=
 \begin{cases}
 (t-\epsilon)_+/t & t>0,\\
 0 & t=0,
 \end{cases}
\eneq
belongs to $A$ by continuous functional calculus. Since $u_i^*u_i$
is the support projection of $|z_i|$, we have
$|y_i|=(|z_i|-\epsilon)_+$ and $\|z_i-y_i\|\le\epsilon$.
Thus \eqref{test} gives $(y_i)\in E_j$ for every $j$, proving one
inclusion.

Conversely, suppose $z\in\bigcap_j\overline{E_j}$. Fix $j$ and
$\epsilon>0$. By continuity of $z\mapsto |z|$ in $\ell^\infty(A)$,
choose $y=(y_i)\in E_j$ so close to $z$ that
$\sup_i\|\,|z_i|-|y_i|\,\|<\epsilon$. By R{\o}rdam's perturbation
lemma \cite[Lemma~2.2]{R92}, we have
$(|z_i|-\epsilon)_+\precsim |y_i|$ for each $i$. Hence
\beq\nonumber
 \phi([(|z_i|-\epsilon)_+])\le \phi([|y_i|])\le s_j
\eneq
on the member $\{i:\phi([|y_i|])\le s_j\}$ of $\mathcal F$.
This proves \eqref{test} and hence the claimed equality.

Each $E_j$ is closed under adjoints because $[|z_i^*|]=[|z_i|]$.
Take $(v_i)\in\ell^\infty(A)$. Since
$(v_i z_i)^*(v_i z_i)\le\|v_i\|^2z_i^*z_i$, we have
$[|v_i z_i|]\le[|z_i|]$. Thus left multiplication preserves $E_j$,
and taking adjoints gives the same assertion on the right.

For addition, let $v,w\in E_{j+1}$. By definition of $E_{j+1}$,
each of the sets
\beq\nonumber
 F_v=\{i:\phi([|v_i|])\le s_{j+1}\},\qquad
 F_w=\{i:\phi([|w_i|])\le s_{j+1}\}
\eneq
belongs to $\mathcal F$, so $F_v\cap F_w\in\mathcal F$.
For every $i\in F_v\cap F_w$, the estimate
$[|v_i+w_i|]\le[|v_i|]+[|w_i|]$ from Section~\ref{pre} gives
\beq\nonumber
 \phi([|v_i+w_i|])\le \phi([|v_i|])+\phi([|w_i|])
 \le 2s_{j+1}\le s_j.
\eneq
Thus $E_{j+1}+E_{j+1}\subseteq E_j$. By continuity of addition,
$\overline{E_{j+1}}+\overline{E_{j+1}}\subseteq\overline{E_j}$.
Consequently the sum of two elements of $I$ belongs to every
$\overline{E_j}$, hence to $I$. Each $E_j$ is also closed under scalar
multiplication, since $[|\lambda z_i|]\leq[|z_i|]$ for $\lambda\in\C$.
By continuity, each $\overline{E_j}$ and hence $I$ is closed under
adjoints, scalar multiplication and multiplication on either side
by elements of $\ell^\infty(A)$. Thus $I$ is a closed two-sided
ideal. Finally, if $z\in c_0(A)$ then $(|z_i|-\epsilon)_+=0$ for
all sufficiently large $i$, so \eqref{test} holds.
\end{proof}

\noindent\emph{Finite matrices.}
No divisibility or separability was used. Under $\Cu(M_s(A))\cong\Cu(A)$
the same tests over $M_s(A)$ give $M_s(I)$. Indeed, the same multiplication
estimate applies to the scalar matrix units in $M_s(\widetilde A)$,
so they preserve the ideal on both sides. Multiplying by
these extracts each entry, and summing single-entry matrices gives
the converse.

\subsection{Divisors in a sequence quotient}
\begin{lemma}[Divisors with small projection defects]\label{smallfull}
Let $A$ be a $C^*$-algebra with $m$-almost divisible $\Cu(A)$ for
some $m\in\N\cup\{0\}$. Let $\pi:\ell^\infty(A)\to Q$ be a quotient map
with $c_0(A)\subseteq\ker\pi$. Let $x_i$ be positive contractions
in $A$ and set $x=\pi((x_i))$. Fix an integer $n\ge1$ and $0<\eta<1$.
\begin{enumerate}
\item There are positive contractions $a_i\in A$ such that
$a=\pi((a_i))\in\Her(x)$ and
\beq\nonumber
 i[a_i-a_i^2]\le[x_i],\qquad n[a]\le[x],\qquad
 [\cut x\eta]\le (m+1)(n+1)[\cut a{1/2}].
\eneq
\item If $Q$ has real rank zero, there is a projection $q\in\Her(x)$
with $n[q]\le[x]$ and $[\cut x\eta]\le(m+1)(n+1)[q]$.
In particular, if $Q$ also has a unit, it contains a full projection
$q$ with $\tau(q)\le 1/n$ for every $\tau\in T(Q)$.
\end{enumerate}
\end{lemma}
\begin{proof}
\textup{(1)} By $m$-almost divisibility and compact containment, we can choose
positive contractions $d_i$ in $A\otimes\opK$ and numbers $\delta_i>0$ with
\beq\nonumber
 ni[d_i]\le[\cut{x_i}{\eta/4}],\qquad
 [\cut{x_i}{3\eta/4}]\le (m+1)(ni+1)[\cut{d_i}{2\delta_i}].
\eneq
Write $b_i=(d_i-\delta_i)_+$. Since $i[d_i]\le[(x_i-\eta/4)_+]$,
cutdown factorization gives a row $R_i=(R_{i1},\ldots,R_{ii})$ over $A\otimes\opK$ with
\beq\nonumber
 R_i^*R_i=b_i^{\oplus i},\qquad
 R_iR_i^*\in\Her((x_i-\eta/4)_+).
\eneq
The off-diagonal entries of $R_i^*R_i$ vanish, so the elements
$c_{ij}=R_{ij}R_{ij}^*$ are pairwise orthogonal. Each is dominated
by $R_iR_i^*$ and hence belongs to the hereditary subalgebra
of $A$ displayed above. Since $R_{ij}^*R_{ij}=b_i$, polar
decomposition gives $[g(c_{ij})]=[g(b_i)]$ for every continuous
$g\ge0$ vanishing at zero.

For each $i$, choose pairwise disjoint closed intervals
$[\alpha_{ij},\beta_{ij}]\subset(0,\delta_i)$ with
$\alpha_{ij}<\beta_{ij}$ for $1\leq j\leq i$.
Let $f_{ij}\colon[0,\infty)\to[0,1]$ be zero on $[0,\alpha_{ij}]$,
linear on $[\alpha_{ij},\beta_{ij}]$ and equal to one on
$[\beta_{ij},\infty)$.
Set $a_i=\sum_{j=1}^i f_{ij}(c_{ij})$.
This is a positive contraction. Put $g_{ij}=f_{ij}-f_{ij}^2$.
The supports of the $g_{ij}$ are disjoint for fixed $i$. Thus
\beq\label{defectestimate}
 [a_i-a_i^2]=\sum_j[g_{ij}(c_{ij})]
 =\sum_j[g_{ij}(b_i)]=\left[\sum_j g_{ij}(b_i)\right]\le[d_i].
\eneq
Combining \eqref{defectestimate} with $i[d_i]\le[x_i]$ gives
$i[a_i-a_i^2]\le[x_i]$.

To prove the two comparisons in $Q$, we use matrices over $A$
whose sizes are independent of $i$. Since $[a_i]\le i[d_i]$,
we have $n[a_i]\le[(x_i-\eta/4)_+]$. Cutdown factorization gives
$V_i\in M_{1,n}(A)$ with
\beq\nonumber
 V_i^*V_i=((a_i-1/i)_+)^{\oplus n},\qquad
 V_iV_i^*\in\Her((x_i-\eta/4)_+).
\eneq
Thus $\|V_i\|\le1$. Put $V=\pi((V_i))$, applying $\pi$ entrywise.
Since $c_0(A)\subseteq\ker\pi$, we have $V^*V=a^{\oplus n}$.
Choose a continuous function $f$ on $[0,1]$ with $f(0)=0$ and
$f=1$ on $[\eta/4,1]$. Multiplication by $f(x_i)$ fixes both
$a_i$ and $V_iV_i^*$. Hence $a,VV^*\in\Her(x)$ and $n[a]\le[x]$.

For the other comparison put $L=(m+1)(n+1)$,
$T_i=(\sum_j (c_{ij}-\delta_i)_+)^{\oplus L}$ and $E_i=a_i^{\oplus L}$.
By orthogonality and the choice of the transition intervals,
\beq\nonumber
 [T_i]=Li[(d_i-2\delta_i)_+],\qquad E_iT_i=T_i .
\eneq
Since $Li\ge(m+1)(ni+1)$, we have $[(x_i-3\eta/4)_+]\le[T_i]$.
Cutting down by a further $\eta/4$ gives $W_i\in M_{L,1}(A)$
with $W_i^*W_i=(x_i-\eta)_+$ and $W_iW_i^*\in\Her(T_i)$.
In particular, $\|W_i\|\le1$. As $E_i$ acts as the identity on
$\Her(T_i)$, we have $(1-E_i)W_iW_i^*(1-E_i)=0$, so $E_iW_i=W_i$.
Functional calculus and passage to $W=\pi((W_i))$ give
\beq\nonumber
 W^*\big((a-1/2)_+\big)^{\oplus L}W
 =\tfrac12 W^*W=\tfrac12(x-\eta)_+ .
\eneq
This proves the covering inequality.

\textup{(2)} Suppose $Q$ has real rank zero. For $a$ as in \textup{(1)},
choose a projection $q\in\Her(a)$ with
$\|a-qaq\|<1/2$. Then $[\cut a{1/2}]\le[q]\le[a]$.
If $Q$ is unital, take $x=1_Q$. Then $[1_Q]\le(m+1)(n+1)[q]$
gives fullness, and $n[q]\le[1_Q]$ gives $n\tau(q)\le1$ for every
$\tau\in T(Q)$.
\end{proof}

\noindent\textit{Remark on matrix amplifications.}
For any fixed $s\ge1$, apply Lemma~\ref{smallfull} to $M_s(A)$
and the entrywise quotient map onto $M_s(Q)$. Indeed,
$\Cu(M_s(A))\cong\Cu(A)$ preserves $m$-almost divisibility, and
\beq\nonumber
 \ell^\infty(M_s(A))/M_s(\ker\pi)
 \cong M_s(\ell^\infty(A)/\ker\pi)=M_s(Q).
\eneq
If $Q$ has real rank zero, so does $M_s(Q)$.

\subsection{Removing a multiple}
\begin{refdef}[Riesz refinement, {\cite[Section 1]{AP}}]
Equip a commutative monoid $M$ with its \emph{algebraic preorder},
so $a\le b$ means $a+c=b$ for some $c\in M$.
We call $M$ a \emph{refinement monoid} if, whenever
$a_1+a_2=b_1+b_2$ in $M$, there are $c_{ij}\in M$ $(1\le i,j\le2)$
with
\beq\nonumber
 a_i=c_{i1}+c_{i2}\quad(i=1,2),\qquad
 b_j=c_{1j}+c_{2j}\quad(j=1,2).
\eneq
\end{refdef}
In particular, $a\le b_1+b_2$ gives a decomposition $a=u_1+u_2$
with $u_i\le b_i$ by refining $a+d=b_1+b_2$. Induction gives the
same assertion for any finite sum. In the tables below the left
margin gives the row sums and the top margin gives the column sums.

\smallskip\noindent
\phantomsection\label{condDC}\textbf{Condition (DC).}
A commutative monoid $M$ with the algebraic preorder satisfies
\textup{(DC)} if the following implication holds for all $a,b,e\in M$.
Suppose that for every integer $n\ge1$ there exist $u_n,v_n\in M$ with
\beq\nonumber
 a=u_n+v_n,\qquad u_n\le b,\qquad nv_n\le e.
\eneq
Then $a\le b$. The bound $e$ is independent of $n$.

\begin{lemma}[Removing a multiple]\label{refine}
Let $M$ be a commutative refinement monoid with the algebraic
preorder satisfying condition~\DC. Then for all $x,y,c\in M$
and every integer $k\ge1$,
\beq\nonumber
 kx+c\le ky+c\quad\Longrightarrow\quad x\le y .
\eneq
\end{lemma}
\begin{proof}
Choose $e$ with $kx+c+e=ky+c$ and refine as follows.
\beq\nonumber
\begin{array}{c|cc}
 &ky&c\\ \hline
 x&f&r\\
 (k-1)x+c+e&g&d
\end{array}
\eneq
Since $x=f+r$, $c=r+d$ and $g+d=(k-1)x+c+e$, we have
$kx+d=f+(k-1)x+c\le f+g+d=ky+d$.

We claim that $f$ and $y$ have a common summand $t$ with $f\le kt$.
Refine $f\le ky$ to write $f=f_1+\cdots+f_k$ with $f_i\le y$.
Starting with $t=0$, suppose that $t$ is a summand of both $y$ and
$\sum_{i<j}f_i$ and dominates each $f_i$ for $i<j$.
Write $y=t+s$ and refine $f_j\le t+s$ to get
$f_j=v+w$ with $v\le t$ and $w\le s$. Then $t+w$ is a summand
of $y$ and of $\sum_{i\le j}f_i$, and dominates every $f_i$ for
$i\le j$. After $k$ steps the resulting $t$ has the asserted property.

Write $x=t+x'$, $y=t+y'$ and put $c'=kt+d$. Substitution into
$kx+d\le ky+d$ gives $kx'+c'\le ky'+c'$. Since $x=f+r\le kt+r$,
\beq\nonumber
 x+2kx'+c'\le kt+r+2kx'+kt+d=2kx+c .
\eneq
Starting from $(x_0,y_0,c_0)=(x,y,c)$, repeat this construction
with $(x_j,y_j,c_j)$ to obtain a common summand $t_j$ and a new
triple $(x_{j+1},y_{j+1},c_{j+1})$. At each step
$x_j=t_j+x_{j+1}$ and $y_j=t_j+y_{j+1}$. Substituting the bound
$x_j+2kx_{j+1}+c_{j+1}\le2kx_j+c_j$ successively gives
$\sum_{j<n}x_j+2kx_n+c_n\le2kx+c$. Since $x_n\le x_j$ for $j<n$,
\beq\nonumber
 x=\sum_{j<n}t_j+x_n,\qquad \sum_{j<n}t_j\le y,\qquad
 nx_n\le\sum_{j<n}x_j\le 2kx+c .
\eneq
Apply condition~\DC{} with $a=x$, $b=y$, $e=2kx+c$,
$u_n=\sum_{j<n}t_j$ and $v_n=x_n$. This gives $x\le y$.
\end{proof}

\subsection{Lifting and diagonal selection}

\begin{lemma}[Lifting a comparison]\label{lifting}
Let $C$ be a $C^*$-algebra, let $J$ be a closed two-sided ideal
and let $\pi:C\to C/J$ be the quotient map. If $x,y\in C_+$ satisfy
$[\pi(x)]\le[\pi(y)]$, then for each $\epsilon>0$ there is
$r\in J_+$ such that
\beq\label{lift}
 [\cut{x}\epsilon]\le [y]+[\cut{r}{\epsilon/4}]
 \quad\text{in }\Cu(C).
\eneq
\end{lemma}
\begin{proof}
Since $\pi(x)\precsim\pi(y)$, choose $d\in C/J$ such that
$\|\pi(x)-d^*\pi(y)d\|<\epsilon/4$. Lift $d$ to $v\in C$. Then
$r=(x-v^*yv-\epsilon/4)_+$ belongs to $J$. In the unitization,
\beq\nonumber
 x\le v^*yv+(r-\epsilon/4)_++(\epsilon/2)1 .
\eneq
Cutdown and subadditivity give \eqref{lift}.
\end{proof}

By the matrix observation after Proposition~\ref{ideal}, we may
apply Lemma~\ref{lifting} to $C=M_s(\ell^\infty(A))$ and $J=M_s(I)$
and evaluate \eqref{lift} coordinatewise, padding diagonal sums by
zeros if necessary.
\begin{proof}[Proof of Theorem~\ref{unperf}]

The inequality $2\phi_{j+1}(H)\le \phi_j(H)$ allows us to apply
Proposition~\ref{ideal}. In \eqref{test} it suffices to take
$\epsilon=1/l$ with $l\in\N$. Thus there are only countably many tests.

\proofstep{Diagonal selection}
Write $\pi$ for the quotient map, also on matrices and on constants.
Fix integers $L,s\ge1$. For each $j$ choose $\ell\ge j+1$ with
$2^{\ell-j-1}\ge L$, so $L\phi_\ell\le \phi_{j+1}$ pointwise.
If $nz\le LH+r$, $n\ge m_\ell$ and $\phi_0(r)\le \phi_{j+1}(H)$, then
\beq\label{absorb}
 \phi_0(z)\le m_\ell \phi_\ell(z)\le n \phi_\ell(z)
 \le L\phi_\ell(H)+\phi_\ell(r)\le 2\phi_{j+1}(H)\le \phi_j(H),
\eneq
where $\phi_\ell(r)\le \phi_0(r)$. In particular, a bounded positive
sequence $(z_i)$ in $M_s(A)$ with $n_i[z_i]\le LH$ and
$n_i\to\infty$ belongs to $M_s(I)$.

Suppose now that $Z^{(n)}=(Z_i^{(n)})_i$ are uniformly bounded
positive sequences in $M_s(A)$ and
$n[\pi Z^{(n)}]\le[\pi Y^{(n)}]$, where $Y^{(n)}$ is a bounded
positive sequence in $M_L(A)$. We claim that there are indices
$n(i)\to\infty$ with $(Z_i^{(n(i))})_i\in M_s(I)$.

Fix a test $(\epsilon,j)$ and choose $\ell$ as above.
For a fixed row $n\ge m_\ell$, put $d_n=\max\{ns,L\}$.
Apply Lemma~\ref{lifting} in $M_{d_n}(\ell^\infty(A))$ to the
$n$-fold diagonal of $Z^{(n)}$ and to $Y^{(n)}$, padding with zeros.
Since $h^{\oplus L}$ is strictly positive in $M_L(A)$, evaluation
at $i$ gives
\beq\nonumber
 n[(Z_i^{(n)}-\epsilon)_+]\le [Y_i^{(n)}]+[(R_i-\epsilon/4)_+]
 \le LH+[(R_i-\epsilon/4)_+]
\eneq
for some $R=(R_i)\in M_{d_n}(I)_+$. The matrix test for $R$ at
$(\epsilon/4,j+1)$ bounds $\phi_0([(R_i-\epsilon/4)_+])$ by
$\phi_{j+1}(H)$ for all sufficiently large $i$. Thus \eqref{absorb}
gives the test $(\epsilon,j)$ for $Z^{(n)}$ eventually in this row.
The size $d_n$ can grow with $n$ because we use $R$ only within
its row. The sizes $s$ and $L$ are fixed throughout.

Enumerate the tests. Choose strictly increasing $n_r$ so that
$n_r$ is at least the largest of the bounds $m_\ell$ for the
first $r$ tests. Next choose strictly increasing $i_r$ so that
these tests hold in row $n_r$ whenever $i\ge i_r$. Taking
$n(i)=n_r$ on $[i_r,i_{r+1})$ and arbitrary values before $i_1$
proves the claim.

To preserve countably many equations modulo $I$, include the tests
for their errors in the enumeration. Each error must be uniformly
bounded and lie in $M_d(I)$ in every row, with $d$ fixed for that
equation. These tests impose conditions only on the thresholds $i_r$.

\proofstep{Real rank zero}
For a positive contraction $x\in Q$ and $0<\eta<1$, apply
Lemma~\ref{smallfull}\textup{(1)} with $n=1$ to positive contractive lifts $x_i$.
Since $i[a_i-a_i^2]\le[x_i]\le H$, \eqref{absorb} makes
$a\in\Her(x)$ a projection with $[\cut x\eta]\le 2(m+1)[a]$.

Fix a positive contraction $x\in Q$ and $0<\delta<1$. We claim that
$b=\cut x\delta$ is fixed by a projection in $\Her(x)$. For each
$n\ge2$ start with $P_0=0$, $b_0=b$. For $1\le j\le n$ apply the
preceding bound to $b_{j-1}$ at cutoff $1/n$ to obtain a projection
$p_j\in\Her(b_{j-1})$. Set
\beq\nonumber
 P_j=P_{j-1}+p_j,\qquad b_j=(1-P_j)b(1-P_j).
\eneq
Since $b_{j-1}$ is orthogonal to $P_{j-1}$, each $P_j$ is a
projection in $\Her(b)$. Compression by $1-P_n$ sends $b_{j-1}$
to $b_n$ and $(b_{j-1}-1/n)_+$ to within $1/n$ of $b_n$.
The compressed cutdown is Cuntz subequivalent to the cutdown itself.
Hence $[(b_n-2/n)_+]\le[(b_{j-1}-1/n)_+]\le 2(m+1)[p_j]$
for every $j\le n$. Summing gives
\beq\nonumber
 n[\cut{b_n}{2/n}]\le 2(m+1)[P_n].
\eneq
Fix one positive contractive lift $(x_i)$ of $x$ for all rows.
For each $n$ choose a positive contractive lift $(P_{n,i})_i$
of the final projection $P_n$ in that row. Apply diagonal selection
with $s=1$ and $L=2(m+1)$ to
\beq\nonumber
 Z_i^{(n)}=((1-P_{n,i})\cut{x_i}\delta(1-P_{n,i})-2/n)_+,\qquad
 Y_i^{(n)}=P_{n,i}^{\oplus 2(m+1)}.
\eneq
Choose a continuous $f$ with $f(0)=0$ and $f=1$ on $[\delta,1]$.
Since $P_n\in\Her(b)$, we have $f(x)P_n=P_n$. Include the errors
$P_{n,i}^2-P_{n,i}$ and $f(x_i)P_{n,i}-P_{n,i}$ in the selection.
Thus $P=\pi((P_{n(i),i})_i)$ is a projection with $P=f(x)Pf(x)\in\Her(x)$.
Removing the cutoff $2/n(i)$ changes the diagonal of the $Z_i^{(n(i))}$
by a sequence in $c_0(A)$. Hence $(1-P)b(1-P)=0$, so
$b^{1/2}(1-P)=0$ and $Pb=b$. It follows that $\|(1-P)x\|\le\delta$.

For a finite set $F$ in a hereditary subalgebra, take
$h_F=\sum_{z\in F}(zz^*+z^*z)$. Applying the preceding construction
to $h_F/\|h_F\|$ when $h_F\ne0$ gives
$\|(1-P)z\|^2,\|z(1-P)\|^2\le\delta\|h_F\|$ for $z\in F$.
Thus each hereditary subalgebra has an approximate identity of
projections, proving real rank zero \cite{BP}.

\proofstep{Verification of condition~\DC{} for $V(Q)$}
Let $V(Q)$ be the monoid of Murray--von Neumann classes of projections
in finite matrices over $Q$, with its algebraic preorder.
Fix $a,b,e\in V(Q)$ and suppose that for each $n\ge1$ we have
\beq\nonumber
 a=u_n+v_n,\qquad u_n\le b,\qquad nv_n\le e.
\eneq
Represent $a,b,e$ by projections $p,q,E$ in a common $M_s(Q)$.
Transport the decomposition of $a$ to $p$ by a partial isometry,
obtaining $r_n\le p$ with $[r_n]_{V}=v_n$ and $[p-r_n]_{V}=u_n$.
Here $[\cdot]_V$ denotes a class in $V(Q)$.
Since $u_n\le b$, there is a partial isometry
$w_n\in qM_s(Q)p$ with
\beq\nonumber
 w_n^*w_n=p-r_n,\qquad qw_n=w_n.
\eneq
Even in a larger matrix algebra, $w_n=qw_np$ lies in this fixed
corner.

Fix positive contractive lifts of $p,q,E$. For each $n$ choose
a positive contractive lift $R^{(n)}$ of $r_n$ and a contractive
lift $W^{(n)}$ of $w_n$. Since $nv_n\le e$, the projection
$r_n^{\oplus n}$ is Murray--von Neumann subequivalent to $E$.
Thus $n[r_n]\le[E]$ in $\Cu(Q)$, and diagonal selection applies to $Z^{(n)}=R^{(n)}$ with the same lift
of $E$ in every row and $L=s$. Include the errors in the two
displayed relations in the selection. The diagonal of the
$R^{(n)}$ belongs to $M_s(I)$, so the image $w$ of the diagonal
of the $W^{(n)}$ satisfies $w^*w=p$ and $qw=w$. Thus
$ww^*\le q$, proving $a=[p]_V\le[q]_V=b$. This proves~\DC.

\proofstep{Unperforation of $V(Q)$}
Real rank zero gives refinement by \cite[Lemma 2.3]{AP}.
Since $V(Q)$ satisfies~\DC, Lemma~\ref{refine} with $c=0$ gives
$x\le y$ whenever $kx\le ky$ in $V(Q)$ and $k\ge1$.

\proofstep{Passage to positive elements}
Suppose $k[a]\le k[b]$ for $a,b\in(Q\otimes\opK)_+$ and $k\ge1$.
Fix $\epsilon>0$. By real rank zero of $Q\otimes\opK$, choose a
projection $p\in\Her(a)$ with $\|a-pap\|<\epsilon$. Then
$[(a-\epsilon)_+]\le[p]$. Since $k[p]$ is compact and $k[p]\le k[b]$,
there is $\delta>0$ with $k[p]\le k[(b-\delta)_+]$. In the same way
choose a projection $q\in\Her(b)$ with $[(b-\delta)_+]\le[q]$.

Every projection in $Q\otimes\opK$ is Murray--von Neumann equivalent
to one in a finite matrix algebra over $Q$. Indeed, compress to a
sufficiently large finite corner and take the spectral projection
above $1/2$. The resulting projection is at distance strictly
less than one from the original projection.
Since Cuntz subequivalence of projections is Murray--von Neumann
subequivalence, $k[p]\le k[q]$ gives $k[p]_V\le k[q]_V$.
Unperforation of $V(Q)$ yields $[p]_V\le[q]_V$, whence
$[(a-\epsilon)_+]\le[p]\le[q]\le[b]$. Letting $\epsilon$ decrease
to zero gives $[a]\le[b]$.
\end{proof}

\section{Comparison of external products}\label{ext}

Robert and R{\o}rdam \cite[Lemma~6.1(i)]{RR} used divisibility
of $[1_B]$ to compare classes from $A$ after tensoring with $1_B$.
Divisibility in $\Cu(A)$ allows us to use any positive element
of $B\otimes\opK$. Neither factor needs to be exact.

\subsection{Comparison with a common second factor}
\begin{theorem}[Comparison of external products]\label{thm:external}
Let $A$ be a simple separable $C^*$-algebra with $m$-almost divisible
$\Cu(A)$ for some $m\in\N\cup\{0\}$. Let $B$ be simple and non-elementary. For every
$x,y\in(A\otimes\opK)_+$ and $b\in(B\otimes\opK)_+$,
\beq\nonumber
 [x]\sd[y]\quad\Longrightarrow\quad
 [x\otimes b]\le[y\otimes b]\quad\text{in }\Cu(A\Min B).
\eneq
\end{theorem}
\begin{proof}
Assume $(k+1)[x]\le k[y]$. Choose positive elements $x'$ and $u$
in the respective stabilizations with $0\ne[x']\ll[x]$ and
$0\ne[u]\ll[b]$. The zero cases are immediate. We will prove
$[x'\otimes u]\le[y\otimes u]$.

Choose $s,t\in\Cu(A)$ with $[x']\ll s\ll[x]$, $t\ll[y]$
and $(k+1)s\le kt$. This is possible since
$(k+1)s\ll(k+1)[x]\le k[y]$ and multiplication by $k$
preserves increasing suprema.

\emph{Reserving a class for the lifting error.}
Since $t\ne0$, Lemma~\ref{smallclass} gives a nonzero class
$c_1\in\Cu(A)$ with $(k+1)c_1\le t$. Choose $0\ne c'\ll c\ll c_1$.
Apply (O5$^+$) to $c+kc_1\le t$ with $c'\ll c$ and $kc\ll kc_1$. We obtain
$z\in\Cu(A)$ with
\beq\nonumber
 c'+z\le t\le c+z,\qquad kc\le z .
\eneq
Consequently
\beq\nonumber
 (k+1)s\le kt\le kc+kz\le(k+1)z .
\eneq
We will remove the common multiple $k+1$ in a quotient and
use $c'$ to absorb the error on lifting.
Choose $a,r\in(A\otimes\opK)_+$ representing $s,z$ respectively,
rescaled so that $h=a+r$ is contractive. Put $D=\Her(h)$ and
$H=[h]$. Both $a$ and $r$ belong to $D$. Since $c'$ is full and
$s+z\le s+t\ll[x]+[y]\le\sup_j jc'$, there is $M\ge1$ with
$H\le s+z\le Mc'$. The full hereditary inclusion identifies
$\Cu(D)$ with $\Cu(A)$. In particular, $\Cu(D)$ is $m$-almost
divisible and $(k+1)[a]\le(k+1)[r]$ in $\Cu(D)$.

\emph{Choosing the tests.}
Put $t_0=u$. Recursively choose nonzero $t_j\in(B\otimes\opK)_+$
with $2[t_{j+1}]\le[t_j]$ by Lemma~\ref{lem:small} applied to $B$.
As $[u]\ll[b]\le\sup_n n[t_j]$, there is a finite $m_j$ with
$[u]\le m_j[t_j]$. Using the identification $\Cu(D)\cong\Cu(A)$,
define
\beq\nonumber
 \phi_j:\Cu(D)\longrightarrow\Cu(A\Min B),\qquad
 \phi_j([d])=[d\otimes t_j]\quad(d\in(A\otimes\opK)_+).
\eneq
By additivity and order preservation in the second variable,
$2\phi_{j+1}\le \phi_j$ and $\phi_0\le m_j\phi_j$ on all of $\Cu(D)$.
Here $m_j$ depends only on $u$ and $t_j$. Thus the hypotheses of
Theorem~\ref{unperf} hold for the separable algebra $D$ with
strictly positive contraction $h$.

\emph{Removing the multiple and lifting.}
Put $I=I(\phi_0,(\phi_j(H))_{j\ge0})$ and $Q=\ell^\infty(D)/I$ as in
Theorem~\ref{unperf}. Write $\pi$ for the quotient map and its
restriction to constant sequences.
Applying the induced map to $(k+1)[a]\le(k+1)[r]$ gives
$(k+1)[\pi a]\le(k+1)[\pi r]$. Unperforation in $\Cu(Q)$
gives $[\pi a]\le[\pi r]$.
Since $[x']\ll [a]$, choose $\epsilon>0$ with $[x']\le[(a-\epsilon)_+]$.
Applying Lemma~\ref{lifting} to the constant sequences $a,r$ and
evaluating at each coordinate gives $R=(R_i)\in I_+$ such that
\beq\nonumber
 [x']\le [(a-\epsilon)_+]\le z+[(R_i-\epsilon/4)_+]\qquad(i\in\N).
\eneq
Choose $j$ with $2^j\ge M$. By \eqref{test}, for all sufficiently
large $i$,
\beq\nonumber
 \phi_0([(R_i-\epsilon/4)_+])\le \phi_j(H)\le M\phi_j(c')
 \le 2^j\phi_j(c')\le \phi_0(c').
\eneq
Applying $\phi_0$ to the comparison at such an $i$ and using $z+c'\le t$ gives
\beq\nonumber
 \begin{aligned}
 \relax [x'\otimes u]=\phi_0([x'])
 &\le \phi_0(z)+\phi_0(c')=\phi_0(z+c')\\
 &\le \phi_0(t)\le \phi_0([y])=[y\otimes u].
 \end{aligned}
\eneq
Take suprema first over approximants to $[x]$ and then to $[b]$.
Since we applied $\phi_0$ after lifting to individual coordinates,
no exactness assumption on $B$ was needed.
\end{proof}

A generalized $\Cu$-morphism $\varphi:S\to T$ is \emph{pure}
if $\varphi(s)\leq\varphi(t)$ whenever $s\sd t$ in $S$,
and if for each $s'\ll s$
and $n\in\N$ there is $v\in T$ with
$nv\le\varphi(s)$ and $\varphi(s')\le(n+1)v$.
Bosa and Vilalta \cite[Definition~3.2]{BV} call this
$\Cu(\JS)$-multiplication and call an order zero map pure if
its induced map has this property.

In the other variable, the argument of Robert and R{\o}rdam
\cite[Lemma~6.1(i)]{RR} works for arbitrary second factors.
\begin{corollary}\label{bothways}
Let $A$ be a simple non-elementary $C^*$-algebra of stable rank
one and let $B$ be any $C^*$-algebra. For each $x\in\Cu(A)$ the
map $p\mapsto x\otimes p$ from $\Cu(B)$ to $\Cu(A\Min B)$ is pure.
In particular, $p\sd q$ implies $x\otimes p\le x\otimes q$.
For each $m\in\N$ there is a single $z\in\Cu(A)$ such that
\beq\label{eq:commondiv}
 m(z\otimes p)\le x\otimes p\le(m+1)(z\otimes p)
 \qquad (p\in\Cu(B)).
\eneq
If $B$ is simple and non-elementary, then for each $p\in\Cu(B)$
the map $x\mapsto x\otimes p$ is also pure. In particular,
$x\sd y$ implies $x\otimes p\le y\otimes p$.
\end{corollary}
\begin{proof}
Both maps are generalized $\Cu$-morphisms by Section~\ref{pre}.
By Theorem~\ref{mainB}, choose $z$ with $mz\le x\le(m+1)z$.
Tensoring with $p$ gives \eqref{eq:commondiv}, which proves the
divisibility assertion for both maps. If $(m+1)p\le mq$, then
\beq\nonumber
 x\otimes p\le z\otimes((m+1)p)\le z\otimes(mq)
   =(mz)\otimes q\le x\otimes q .
\eneq

If $B$ is simple and non-elementary and $(k+1)x\le ky$, apply
Lemma~\ref{lem:hull} to the matrix entries of representatives of
$x,y$ and of a sequence implementing this comparison. As in
Lemma~\ref{lem:refining}, the comparison holds in $\Cu(A_0)$ for
the resulting separable subalgebra $A_0$. Apply
Theorems~\ref{mainB} and~\ref{thm:external} to obtain
$x\otimes p\le y\otimes p$ after inclusion.
\end{proof}

\begin{corollary}\label{compare}
Let $A$ be a simple separable $C^*$-algebra with $m$-almost divisible
$\Cu(A)$ for some $m\in\N\cup\{0\}$. Let $B$ be simple and
non-elementary. Let $x,y\in(A\otimes\opK)_+$ with $y\ne0$.
If $\lambda([x])<\lambda([y])$ for every nonzero densely finite
functional $\lambda$ on $\Cu(A)$, then
\beq\nonumber
 [x\otimes b]\le[y\otimes b]\quad\text{in }\Cu(A\Min B)
 \qquad\bigl(b\in(B\otimes\opK)_+\bigr).
\eneq
\end{corollary}
\begin{proof}
For each $\epsilon>0$, Lemma~\ref{trace} gives
$[(x-\epsilon)_+]\sd[y]$. Apply Theorem~\ref{thm:external} to $(x-\epsilon)_+$,
$y$ and $b$, then take the supremum as $\epsilon\downarrow0$.
\end{proof}

\subsection{Division of ranks}
The intermediate classes $p,q$ in the following rank estimate
will also be used to normalize quasitraces in Lemma~\ref{base}.

\begin{lemma}\label{divide}
Let $A$ be a $C^*$-algebra with $m$-almost divisible $\Cu(A)$
for some $m\in\N\cup\{0\}$.
Let $x\ll y$ in $\Cu(A)$, let $d\ge1$
be an integer and let $\epsilon>0$. There exist $a,p,q$ such that
\beq\nonumber
  da\le y,\qquad da\le p,\qquad x\ll p\ll q,\qquad
 \rk q\le d\rk a+\epsilon\rk y
\eneq
on all functionals finite at $y$, where the order relations hold
in $\Cu(A)$. In particular,
\beq\nonumber
 \rk x\le d\rk a+\epsilon\rk y,\qquad
 \rk q\le\min\{\rk p,\rk y\}+\epsilon\rk y .
\eneq
\end{lemma}
\begin{proof}
Fix $d$. Call $\delta>0$ admissible if for every $x\ll y$ one can
find $a,q$ with
\beq\nonumber
 da\le y,\qquad x\ll q,\qquad da\ll q,\qquad
 \rk q\le d\rk a+\delta\rk y
\eneq
on functionals finite at $y$. The value $1$ works with $a=0$ and
$q=y$. We show that for every $N\ge1$ we can replace an admissible
$\delta$ by $1/N+\theta\delta$, where $\theta=(2m+2)/(2m+3)$.

Choose $x\ll x_0\ll x_1\ll y$. By $m$-almost divisibility and interpolation
choose
\beq\nonumber
 z_1\ll\cdots\ll z_{N+1}\ll z,\qquad
 dNz\le y,\qquad x_1\le(m+1)(dN+1)z_1 .
\eneq
Indeed, apply divisibility to $x_2\ll y$ with $x_1\ll x_2$, then
approximate the divisor from below.
Put $u=z_1+\cdots+z_N$ and $v=z_2+\cdots+z_{N+1}$. Then
\beq\nonumber
 du\ll dv\le y,\quad x_1\le 2(m+1)du,\quad
 d(\rk v-\rk u)=d(\rk{z_{N+1}}-\rk{z_1})\le \rk y/N .
\eneq
By (O5) choose $r$ with $du+r\le y\le dv+r$. Apply (O6) to
$x_0\ll x_1\le dv+r$ to obtain $y'\le x_1,r$ with $x_0\le dv+y'$.
Choose $x'\ll y'$ with $x\ll dv+x'$. Since $du+y'\le y$ and
$y'\le2(m+1)du$, we have $\rk{y'}\le\theta\rk y$.

Apply admissibility to $x'\ll y'$ to obtain $a',q'$.
For $a=u+a'$ and $q=dv+q'$ we get $da\le y$, $x,da\ll q$ and
\beq\nonumber
 \rk q\le d\rk v+d\rk{a'}+\delta\rk{y'}
 \le d\rk a+(1/N+\theta\delta)\rk y .
\eneq
Thus the infimum of the admissible errors satisfies
$c\le1/N+\theta c$ for every $N$, so $c=0$. Choose an admissible
error below $\epsilon$ and take $p$ sufficiently far along a rapidly
increasing approximation of $q$ that $x\ll p$ and $da\le p$.
\end{proof}

\subsection{Pure maps and a common divisor}
We deduce the following from Lemma~\ref{divide}. It also follows
from functional divisibility \cite[Definition~4.3(L) and
Proposition~4.9]{APTV} and Lemma~\ref{trace}.

\begin{proposition}\label{source}
Let $A$ be simple with $m$-almost divisible $\Cu(A)$ for some
$m\in\N\cup\{0\}$. For $x'\ll x$ in $\Cu(A)$ and
$n\ge1$, we have $x'\sd(n+1)a$ for some $a\in\Cu(A)$ satisfying $na\le x$.
\end{proposition}
\begin{proof}
Assume $x'\ne0$ and choose $x'\ll s\ll t\ll x$. By simplicity
$t\le Ls$ for a finite $L$. Choose $\delta>0$ with
$(n+1)L\delta<1$. Lemma~\ref{divide} gives $na\le t$ and
$\rk s\le n\rk a+\delta\rk t$ on $\Fin(A)$. If $a=0$, replace it
by a nonzero class with $na\le t$ by Lemma~\ref{smallclass}. This preserves the estimate.
For each $\lambda\in\Fin(A)$ we have $0<\lambda(s)<\infty$, so
\beq\nonumber
 (n+1)\lambda(a)\ \ge\
 \frac{n+1}{n}(1-L\delta)\lambda(s)>\lambda(s).
\eneq
Lemma~\ref{trace} now gives $x'\sd(n+1)a$, also when
$\Fin(A)$ is empty. If $x'=0$ take $a=0$.
\end{proof}

\begin{corollary}\label{puremap}
Let $A$ be a simple separable $C^*$-algebra with $m$-almost divisible
$\Cu(A)$ for some $m\in\N\cup\{0\}$. Let $B$ be simple and non-elementary.
For all $x',x\in(A\otimes\opK)_+$ with $[x']\ll[x]$ and every
integer $n\ge1$, there exists $a\in(A\otimes\opK)_+$ such that
\beq\nonumber
 n[a]\le[x]\quad\text{and}\quad
 [x'\otimes b]\le(n+1)[a\otimes b]
 \quad\text{for every } b\in(B\otimes\opK)_+ .
\eneq
In particular, $\rho_b\colon [x]\mapsto[x\otimes b]$ is pure for
every such $b$. If $B$ is unital, the first-factor embedding
$A\to A\Min B$ is a pure $*$-homomorphism.
\end{corollary}
\begin{proof}
By Proposition~\ref{source}, choose $a$ with $n[a]\le[x]$ and
$[x']\sd(n+1)[a]$. Theorem~\ref{thm:external} gives the desired
comparison for every $b$. Applying $\rho_b$ to $n[a]\le[x]$
gives the other divisibility inequality, so $\rho_b$ is pure
by the same theorem. Take $b=1_B$ for the last assertion.
\end{proof}

\begin{corollary}\label{pureimage}
Let $A$ be simple with $m$-almost divisible $\Cu(A)$ for some
$m\in\N\cup\{0\}$. If $A$ is separable and $B$ is simple and
non-elementary, then $[x\otimes b]$ is almost divisible in
$\Cu(A\Min B)$ for all $x\in(A\otimes\opK)_+$ and
$b\in(B\otimes\opK)_+$.

For any such simple $A$, without requiring separability, every
generalized $\Cu$-morphism $\varphi:\Cu(A)\to S$ into a Cu-semigroup
$S$ satisfying $\varphi(s)\le\varphi(t)$ whenever $s\sd t$
is pure.
\end{corollary}
\begin{proof}
For $z\ll[x\otimes b]$, preservation of suprema gives
$z\le[(x-\epsilon)_+\otimes b]$ for some $\epsilon>0$.
Apply Corollary~\ref{puremap} to $x'=(x-\epsilon)_+$ and $x$.
For the second assertion apply the given morphism to the two
inequalities in Proposition~\ref{source}.
\end{proof}

\section{Quasitracial quotients and uniform property
\texorpdfstring{$\Gamma$}{Gamma}}\label{direct}

Toms \cite[Theorem~1]{TomsGamma} answered Question~\ref{q:gamma}
negatively even in the simple unital stably finite case
\cite[Problem~XIX]{STW}. Vaccaro \cite[Theorems~A and~B]{Vaccaro}
proved uniform property $\Gamma$ for Villadsen algebras of the
first type \cite[Problem~XX]{STW} and, more generally, for simple
separable unital non-elementary stably finite algebras of stable
rank one and tracially locally finite nuclear dimension. Kessinger
and Toms \cite{KT} treated unital separable ASH-algebras of
subquadratic growth without nonzero finite-dimensional representations.

For simple separable unital infinite-dimensional nuclear $A$ with
$T(A)\ne\varnothing$, tracial $m$-almost divisibility already
suffices. Indeed, \cite[Theorem~1.1]{FuRR} gives real rank zero of
the tracial sequence quotient, hence of the uniform tracial
ultrapower. By uniform $2$-norm density on bounded sets, this is
also the ultrapower of the uniform tracial completion. OpenAI's
solution of \cite[Problem~XXI]{STW} then gives uniform property
$\Gamma$ \cite[Theorem~1.1]{Split}. Since stable rank one implies
tracial almost divisibility \cite[Proposition~A.5]{FuRR}, this
recovers the simple unital stable rank one case of
Theorem~\ref{thm:gamma} and Corollary~\ref{cor:tracial-ranks}.

For earlier real rank zero results for quasitracial quotients, see
\cite[Theorem~A]{FuSR} and \cite[Corollary~9.2]{FuRR}.
Here $m$-almost divisibility of $\Cu(A)$ allows us to dispense
with simplicity and a unit. We use Theorem~\ref{unperf} to obtain
real rank zero and then apply the finite-set splitting theorem
of \cite{Split} in the nuclear case.

\subsection{Central lifting}
We use the pseudometric $\|z-w\|_{2,\tau}^{2/3}$
of \cite[Lemma 3.5]{H}. Here $\|z\|_{2,\tau}=\tau(z^*z)^{1/2}$,
and for $z\in M_s(A)$ we put
$\|z\|_{2,Y}=\sup_{\tau\in Y}\|z\|_{2,\tau}\le\sqrt{s}\|z\|$.

A c.p.c.\ order zero map from $M_n$ lifts through every quotient
as a c.p.c.\ order zero map \cite[Proposition 1.8]{CETW}.

\begin{lemma}\label{qlift}
Let $A$ be separable, let $\varnothing\ne Y\subseteq\QT(A)$,
and let $\mathcal F$ be the cofinite filter or a free ultrafilter
on $\N$. Put $\phi_j([b])=(2^{-j}d_\tau(b))_{\tau\in Y}$ and let
$\mathbf 1_Y$ be the constant function one on $Y$. In the notation
of Proposition~\ref{ideal}, set
\beq\nonumber
 N_{\mathcal F}=I_{\mathcal F}(\mathrm{id}_{\Cu(A)},\mathbf 0),
 \qquad
 J_{Y,\mathcal F}=I_{\mathcal F}(\phi_0,(2^{-j}\mathbf 1_Y)_{j\ge0}).
\eneq
Write $P=\ell^\infty(A)/N_{\mathcal F}$ and
$Q=Q_{Y,\mathcal F}=\ell^\infty(A)/J_{Y,\mathcal F}$, with $A'$
denoting the commutant of the constant image in each quotient.
Then $P\cap A'\to Q\cap A'$ is onto. For $n\ge1$ every c.p.c.\
order zero map $M_n\to Q\cap A'$ lifts to c.p.c.\ order zero maps
$M_n\to A$ whose commutators with $A$ tend to zero in norm
along $\mathcal F$.

For the cofinite filter, if $\Cu(A)$ is $m$-almost divisible for some
$m\in\N\cup\{0\}$, then $Q$ has real rank zero and $\Cu(Q)$ is unperforated.
\end{lemma}
\begin{proof}
The zero sequence of bounds in \eqref{test} gives
$(z_i)\in N_{\mathcal F}$ exactly when $\lim_{\mathcal F}\|z_i\|=0$.
For $z\in M_s(A)$ and $\gamma>0$, spectral calculus gives
\beq\nonumber
 \gamma^2 d_\tau((|z|-\gamma)_+)\le \tau(z^*z)
 \le s\gamma^2+\|z\|^2d_\tau((|z|-\gamma)_+).
\eneq
Thus $(z_i)\in J_{Y,\mathcal F}$ exactly when
$\lim_{\mathcal F}\|z_i\|_{2,Y}=0$. In particular
$N_{\mathcal F}\subseteq J_{Y,\mathcal F}$. For a strictly positive
contraction $h\in A$, $d_\tau(h)=1$ on $Y$, so
$\phi_j([h])=2^{-j}\mathbf 1_Y$. Theorem~\ref{unperf} therefore applies
with $S=[0,\infty]^Y$ and $m_j=2^j$ in the cofinite case under the
divisibility hypothesis.

As in \cite[Lemma 1.2]{CETW}, let $x\in P$ lift a member of
$Q\cap A'$ and take a quasicentral approximate identity of positive
contractions for $C^*(A,x)\cap\ker(P\to Q)$ in $C^*(A,x)$.
For a dense sequence $(d_k)$ in the unit ball of $A$, choose a term
$e^{(n)}$ with
$\|[e^{(n)},d_k]\|,\|(1-e^{(n)})[x,d_k]\|<1/n$ for $k\le n$.
Lift to positive contractions $e_i^{(n)}$. Choose decreasing
$U_n\in\mathcal F$ contained in $\{i:i\ge n\}$ where the coordinate
estimates hold with $2/n$ and $\sup_{\tau\in Y}\tau((e_i^{(n)})^2)<1/n$.
Use row $n$ on $U_n\setminus U_{n+1}$ and zero off $U_1$.
This gives $e\in\ker(P\to Q)\cap A'$ with $(1-e)[x,A]=0$.
Thus $(1-e)x$ is a central lift. Apply order zero lifting first
to this surjection and then to $\ell^\infty(A)\to P$.
\end{proof}

We omit the filter in $Q_{Y,\mathcal F}$ and $J_{Y,\mathcal F}$
for ordinary convergence. For $Y=T(A)$ and a free ultrafilter $\omega$ write
$A^\omega=Q_{T(A),\omega}$.

For a separable $A$ with nonempty compact $T(A)$, fix a free
ultrafilter $\omega$. A limit trace is given by
$\sigma([(a_i)])=\lim_\omega\tau_i(a_i)$ for a sequence
$\tau_i\in T(A)$. Uniform property $\Gamma$ asks, for each $n\ge2$,
for orthogonal projections $p_1,\ldots,p_n\in A^\omega\cap A'$
summing to the unit and satisfying
$\sigma(p_ja)=\sigma(a)/n$ for every $a\in A$, every limit trace
$\sigma$ and every $j$. Uniform McDuffness asks for a unital copy
of $M_n$ in this commutant for each $n$.

\subsection{Splitting traces}

\begin{theorem}[Finite-set central splitting, {\cite[Theorem 1.3]{Split}}]\label{splitthm}
Let $C\subseteq Q$ be a unital inclusion of $C^*$-algebras.
Suppose $C$ is nuclear, $Q$ has real rank zero and
$T(Q)\ne\varnothing$. Suppose also that for every $\delta>0$
there is a full projection $g\in Q$ with
$\sup_{\sigma\in T(Q)}\sigma(g)<\delta$.
Given a finite set $K$ of unitaries in $C$ and $\epsilon>0$,
there is a projection $P\in Q$ such that for every $x\in K$,
\beq\label{splitfinite}
 \sup_{\sigma\in T(Q)}\|[P,x]\|_{2,\sigma}<\epsilon,\qquad
 \sup_{\sigma\in T(Q)}|\sigma(Px)-\tfrac12\sigma(x)|<\epsilon .
\eneq
\end{theorem}

The same estimates hold for any finite $F\subset C$. Write each
$x\in F$ as a linear combination of unitaries. Take $K$ to be the
finite set of all these unitaries and let $L\ge1$ bound the sum of
the absolute values of the coefficients for each $x$. Applying
Theorem~\ref{splitthm} with tolerance $\epsilon/L$ gives \eqref{splitfinite} on $F$.

\begin{theorem}[Uniform property $\Gamma$ and uniform McDuffness]\label{thm:gamma}
Let $A$ be a separable nuclear $C^*$-algebra with nonempty
weak$^*$ compact tracial state space. If $\Cu(A)$ is $m$-almost
divisible for some $m\in\N\cup\{0\}$, then $A$ has uniform
property $\Gamma$ and is uniformly McDuff.

\smallskip\noindent
In particular, if $A$ is simple, non-elementary and of stable rank
one, then $A$ has uniform property $\Gamma$ and is uniformly McDuff.
\end{theorem}
\ifdim\dimexpr\pagegoal-\pagetotal\relax<7\baselineskip\newpage\fi
\begin{proof}
Let $A$ be separable and nuclear with $m$-almost divisible
$\Cu(A)$ and nonempty compact $X=T(A)$. We first construct a
single central projection splitting every limit trace in half.
The ordinary sequence quotient $Q=Q_X$ has real rank zero by
Lemma~\ref{qlift}.
An increasing positive contractive approximate identity $(e_i)$
of $A$ represents $1_Q$. Indeed $\tau(e_i)\to1$ uniformly on $X$
by compactness, and in the unitization
$\|(1-e_i)z\|_{2,\tau}^2\le\|z\|^2(1-\tau(e_i))$, also on the right.
Every sequence $\tau_i\in X$ and free ultrafilter $\omega$ therefore
give a tracial state $\sigma([(z_i)])=\lim_\omega\tau_i(z_i)$ on $Q$.
Write $\iota:A\to Q$ for the map on constant sequences.
The unital algebra $C=C^*(\iota(A),1_Q)$ is nuclear as a quotient
of a unitization of $A$. Lemma~\ref{smallfull}\textup{(2)} with $x=1_Q$ supplies the full
projections required by Theorem~\ref{splitthm}. The bound $n[q]\le[1_Q]$
controls every trace on $Q$, even if its representation as a limit
of traces on $A$ is unknown.

Take finite sets $F_k$ increasing to a dense union in the unit
ball of $A$. Apply the finite-set version of Theorem~\ref{splitthm} to $\iota(F_k)$ with tolerance
$1/k$ and lift the resulting projection to positive contractions
$(p_{k,i})_i$ in $A$. For all sufficiently large $i$ the following hold for every $d\in F_k$.
\beq\nonumber
 \two{p_{k,i}^2-p_{k,i}}<1/k,\quad
 \two{[p_{k,i},d]}<2/k,\quad
 \sup_{\tau\in X}|\tau(p_{k,i}d)-\tfrac12\tau(d)|<2/k.
\eneq
The first bound follows from the definition of the quotient.
If either of the other two bounds fails infinitely often, finiteness
of $F_k$ gives a fixed $d\in F_k$ and an infinite set of indices on
which the same bound fails. At each such index $i$, choose
$\tau_i\in X$ for which the corresponding quantity exceeds $1/k$.
Choose $\tau_i\in X$ arbitrarily elsewhere. Along a free ultrafilter
containing this set, the resulting limit trace contradicts
\eqref{splitfinite}.

Choose one such coordinate per row and fix a free ultrafilter
$\omega$. Let $T_\omega(A)$ denote the varying limit traces on
$A^\omega$. The selected sequence gives a
projection $P\in A^\omega\cap A'$ satisfying
\beq\nonumber
 \sigma(Pd)=\tfrac12\sigma(d)\qquad(d\in A,\ \sigma\in T_\omega(A)).
\eneq
This is uniform property $\Gamma$ by
\cite[Proposition 2.3]{CETW}. There is no nonzero finite-dimensional
quotient of $A$. Otherwise lift a rank-one projection in a matrix
quotient to a positive contraction $a$. Applying $m$-almost divisibility to
$[(a-1/2)_+]\ll[a]$ with $n=2$ and passing to that quotient would
give a divisor of rank zero covering a rank-one class.

By \cite[Theorem~4.6]{CETW}, $A$ is uniformly McDuff.

For the last assertion, Theorem~\ref{mainB} gives almost divisibility
of $\Cu(A)$, so the first assertion applies with $m=0$.
\end{proof}

For nonempty compact $T(A)$, write $\overline{A}^{\,T(A)}$ for
the algebra of norm-bounded $\|\cdot\|_{2,T(A)}$-Cauchy sequences
modulo those converging to zero in this seminorm \cite{CCEGSTW}.

\begin{corollary}[Ranks of the uniform tracial completion]\label{cor:tracial-ranks}
Let $A$ be a separable nuclear $C^*$-algebra with nonempty
weak$^*$ compact tracial state space $T(A)$. If $\Cu(A)$ is
$m$-almost divisible for some nonnegative integer $m$, then the
uniform tracial completion $\overline{A}^{\,T(A)}$ has real rank
zero and stable rank one.

In particular, the same conclusion holds if $A$ is simple,
non-elementary and of stable rank one.
\end{corollary}
\begin{proof}
By Theorem~\ref{thm:gamma}, $A$ has uniform property $\Gamma$.
Thus $(\overline{A}^{\,T(A)},T(A))$ is a factorial tracially
complete $C^*$-algebra with property $\Gamma$ by
\cite[Propositions~3.23(iv) and~5.20]{CCEGSTW}. It therefore has
complemented partitions of unity by \cite[Theorem~1.4]{CCEGSTW}.
Theorems~A and~B of Evington and Tikuisis \cite{ET} now give
real rank zero and stable rank one, respectively.
In the simple non-elementary case, Theorem~\ref{mainB} gives
almost divisibility of $\Cu(A)$ under stable rank one, so we may
take $m=0$.
\end{proof}

\section{Jiang--Su stability of tensor products}\label{product}

Proposition~\ref{pass} uses comparison of external products to
control the defect of an order zero map. Nuclearity enters when
we obtain these maps from Theorem~\ref{thm:gamma}.

\subsection{Order zero maps and tracial approximate divisibility}\label{tracialdef}
Hirshberg and Orovitz \cite{HO} introduced tracial $\JS$-absorption
for simple unital algebras. Following \cite[Definition~3.1]{CLS},
a simple algebra $C\ne\C$ is tracially
$\JS$-stable if for every finite set $F\subset C$, $\epsilon>0$,
$0\ne a,b\in C_+$ and $n\ge1$, there is a c.p.c.\ order zero map
$\phi:M_n\to C$ satisfying
\beq\label{tztest}
 (b(1-\phi(1))b-\epsilon)_+\precsim a,\qquad
 \sup_{\|z\|\le1}\|[\phi(z),d]\|<\epsilon\quad(d\in F).
\eneq
Here $1$ denotes the unit of the unitization when necessary.
By restriction to scalars it suffices to take $n\ge2$. We may
also test $b$ on a positive contractive approximate unit. Indeed,
for $t=1-\phi(1)$ and a member $e$ of this approximate unit,
\beq\nonumber
 \|btb-b(ete-\delta)_+b\|
 \le 2\|b\|\|b-be\|+\delta\|b\|^2 .
\eneq
Choose $e$ and $\delta>0$ so that the right side is below
$\epsilon$ and use \eqref{tztest} for $e$ with tolerance $\delta<\epsilon$, followed by the perturbation lemma.

For simple non-elementary $C$, \eqref{tztest} is equivalent to (TAD-2) of
\cite[Definition~4.4]{FLL}. Indeed, writing $\iota(t)=t$, the
corresponding homomorphism
$\psi:C_0((0,1])\otimes M_n\to C$ satisfies
$\psi(\iota\otimes z)=\phi(z)$ \cite{WZ}. For the prescribed
positive contraction $e$ in (TAD-2), take $b=e^{1/2}$ (the zero map suffices for $e=0$) in
\eqref{tztest}. Polynomial approximation in the generators
$\iota\otimes e_{jk}$ gives the required commutator estimates on
any finite subset of the cone. Conversely, take $e=u^2$ for $u$
sufficiently far along a positive contractive approximate unit.
A commutator bound $\delta$ on the generators gives a bound
$n^2\delta$ on the image under $\phi$ of the unit ball of $M_n$.
The preceding reduction gives \eqref{tztest}.

For separable simple non-elementary $C$, (TAD-2) is equivalent
to (TAD), (TAD-3) and tracial approximate divisibility in the
sense of Fu and Lin \cite[Definition~5.2]{FL}, by
\cite[Theorem~4.11 and Remark~4.12(1)]{FLL}.

\subsection{Normalizing the quasitraces}
We will arrange the following condition on a full hereditary subalgebra
$D$ of the stabilization of the first factor.
\beq\label{norm}
 \begin{gathered}
 X=\QT(D)\ \text{is nonempty and compact, and every densely finite}\\
 \text{lower semicontinuous $2$-quasitrace on }D\text{ is bounded.}
 \end{gathered}
\eneq
\begin{lemma}[Normalization on a hereditary subalgebra]\label{base}
Let $A$ be simple and separable with $m$-almost divisible
$\Cu(A)$ for some $m\in\N\cup\{0\}$. Suppose $\Cu(A)$ admits a nonzero
densely finite functional.
There is a full hereditary subalgebra $D\subset A\otimes\opK$
with $X=\QT(D)$ nonempty and compact and all densely finite lower
semicontinuous $2$-quasitraces bounded.
\end{lemma}
\begin{proof}
Choose $0\ne x_0\ll y_0\ll z$ in $\Cu(A)$ and $L\ge1$ with
$y_0\le Lx_0$. For $n\ge1$ apply Lemma~\ref{divide} to
$x_{n-1}\ll y_{n-1}$ with $d=1$ and error $2^{-n}/(L+1)$,
writing $x_n=p$ and $y_n=q$. Then $x_{n-1}\ll x_n\ll y_n$.
On $\Fin(A)$ induction gives
\beq\nonumber
 \rk{y_n}\le\min\{\rk{y_{n-1}},\rk{x_n}\}+2^{-n}\rk{x_0},
 \qquad \rk{y_n}\le\Big(L+\sum_{j=1}^n2^{-j}\Big)\rk{x_0}.
\eneq
Indeed, the second bound at stage $n-1$ controls the relative error
at stage $n$. For $v=\sup_n x_n$ the tail of this sum gives
\beq\nonumber
 \rk{x_n}\le\rk v\le\rk{y_n}+2^{-n}\rk{x_0}
 \le\rk{x_n}+2^{1-n}\rk{x_0}\qquad(n\ge1).
\eneq

Thus $S=\{\lambda:\lambda(v)=1\}$ meets every nonzero densely
finite ray. It is closed in the compact space of functionals.
Indeed, let $\lambda_i\to\lambda$ with $\lambda_i\in S$.
By \cite[Theorem 4.4 and (4.2)]{ERS}, $\lambda(v)\le1$, so
$\lambda$ is densely finite by fullness of $v$. Since $x_n\ll y_n$,
\beq\nonumber
 1-2^{1-n}\le\limsup_i\lambda_i(x_n)\le\lambda(y_n)
 \le\lambda(v)+2^{-n}.
\eneq
Here the last bound also holds for the zero functional. Letting
$n\to\infty$ gives $\lambda(v)=1$.

Realize $v=[h]$ for a positive contraction $h$ and set $D=\Her(h)$.
The quasitrace corresponding to $\lambda\in S$ restricts to one of
norm $\lambda(v)=1$ on $D$. The full hereditary inclusion induces a
$\Cu$-isomorphism. Thus every nonzero densely finite lower semicontinuous
$2$-quasitrace on $D$ is a positive multiple of one of these restrictions.
For a net $\lambda_i\to\lambda$ in $S$, with quasitraces $\tau_i,\tau$,
and $b\in M_s(D)_+$, \cite[Theorem 4.4]{ERS} gives
\beq\nonumber
 \limsup_i\tau_i((b-\delta)_+)\le\tau(b)\le\liminf_i\tau_i(b)
 \qquad(\delta>0).
\eneq
The cut changes each value by at most $s\delta$ on the abelian
algebra generated by $b$. Restriction is therefore continuous, and
its image $\QT(D)$ is compact.
\end{proof}

\subsection{From central maps to comparison of the defect}
\begin{lemma}[{\cite[Corollary~3.8 and Theorem~4.2]{CLS}, \cite[Proposition~6.12]{AGJP}}]\label{tzpure}
Every simple tracially $\JS$-stable $C^*$-algebra $C$ is pure and
has strict comparison with respect to lower semicontinuous
$2$-quasitraces.
\end{lemma}

For almost divisibility in Lemma~\ref{tzpure}, apply
\cite[Proposition~6.12]{AGJP} to $C\otimes\opK$ using
\cite[Corollary~3.8]{CLS}. Every $x'\ll[a]$ in $\Cu(C)$ lies
below a cutdown of $a\in(C\otimes\opK)_+$, so the resulting
inequalities give \eqref{mad} with $m=0$.

\begin{proposition}[Comparison of the defect]\label{pass}
Let $A$ be simple and separable with $m$-almost divisible $\Cu(A)$
for some $m\in\N\cup\{0\}$. Let $B$ be simple and non-elementary.
Then $A\otimes B$ is pure and tracially $\JS$-stable if either of the
following conditions holds.
\begin{enumerate}
\item $\Cu(A)$ has no nonzero densely finite functional.
\item $X=\QT(A)$ is nonempty and compact, and every
densely finite lower semicontinuous $2$-quasitrace on $A$ is bounded.
Moreover, for every integer $n\ge2$ there are c.p.c.\ order zero
maps $\phi_i:M_n\to A$ such that
\beq\nonumber
 \|[\phi_i(z),d]\|\to0\quad(z\in M_n,\ d\in A),\qquad
 \inf_{\tau\in X}\tau(\phi_i(1))\to1.
\eneq
\end{enumerate}
\end{proposition}
\begin{proof}
Fix $0\ne a\in(A\otimes B)_+$. By Kirchberg's slice lemma
\cite[Lemma 4.1.9]{RS} there are nonzero $a_0\in A_+$ and $b\in B_+$
with $a_0\otimes b\precsim a$. This element generates the whole
product as an ideal, since each of its factors generates its
respective algebra. This also proves simplicity of $A\otimes B$.

Fix a finite set $F\subset A\otimes B$, $\epsilon>0$ and $n\ge2$.
By the reduction following \eqref{tztest}, we may take the
compressing element to be $f\otimes u$ where $f$ ranges over
a positive contractive approximate identity of $A$ and
$u=(h-\delta)_+$ with $h$ ranging over one of $B$ and $\delta\downarrow0$.
Set $w=\min(h/\delta,1)$ by functional calculus. Then $wu=u$,
and $w$ also forms an approximate identity since $w\ge u$.
Take the pair sufficiently far out for the commutator estimates
below. As $[u]\ll[h]$, choose $r$ with $[u]\le r[b]$.

Take $\phi_i:M_n\to A$ as in (2), using zero maps in (1). Put
\beq\nonumber
 t_i=f(1-\phi_i(1))f,\qquad e_i=(t_i-\epsilon)_+ .
\eneq
In case (2) we may suppose $0<\epsilon<1$. Put $p_i=\phi_i(1)$,
$\alpha=\epsilon/2$ and $s_i=(1-p_i-\alpha)_+$ in the unitization.
Since $\|t_i-fs_if\|\le\alpha$,
\beq\nonumber
 [e_i]\le[fs_if]=[s_i^{1/2}f^2s_i^{1/2}].
\eneq
The last representative belongs to $A$ and is orthogonal to
$q_i=(p_i-(1-\alpha))_+$. Thus $d_\tau(e_i)+d_\tau(q_i)\le1$.
Spectral calculus in the abelian algebra generated by $p_i$ gives
$\tau(p_i)\le 1-\alpha+\alpha d_\tau(q_i)$, and consequently
\beq\nonumber
 d_\tau(e_i)\le\alpha^{-1}(1-\tau(p_i))\qquad(\tau\in X).
\eneq
The estimate holds for nonunital $A$ without extending the
quasitrace to its unitization. The function
$\tau\mapsto d_\tau(a_0)$ has a strictly positive minimum on $X$
by lower semicontinuity, simplicity and compactness. Hence
$r d_\tau(e_i)<d_\tau(a_0)$ uniformly on $X$ for large $i$.
By the boundedness hypothesis the corresponding rank inequality
holds on $\Fin(A)$. In (1) this inequality is vacuous.
In both cases use $[u]\le r[b]$ and apply
Corollary~\ref{compare} to $e_i^{\oplus r}$ and $a_0$ to obtain
\beq\label{defect}
 [e_i\otimes u]\le r[e_i\otimes b]
 \le[a_0\otimes b]\le[a].
\eneq

For large $i$ the c.p.c.\ order zero map
$\theta_i(z)=\phi_i(z)\otimes w$ has the required commutator
bound on $F$. Indeed on $d\otimes q$ the bound for $\|z\|\le1$ is
$\|[\phi_i(z),d]\|\|q\|+\|d\|\|[w,q]\|$. Approximate $F$ by finite
sums and use compactness of the unit ball of $M_n$.
Since $wu=u$, functional calculus gives
\beq\nonumber
 \big((f\otimes u)(1-\theta_i(1))(f\otimes u)-\epsilon\big)_+
 =(t_i\otimes u^2-\epsilon)_+\le e_i\otimes u^2\precsim a
\eneq
by \eqref{defect}. This verifies \eqref{tztest}. Apply
Lemma~\ref{tzpure}.
\end{proof}

\subsection{Proofs of the tensor product theorems}

\phantomsection\label{proofD}
\begin{proof}[Proof of Theorem~\ref{mainD}]
Let $A$ be simple, separable and nuclear with $m$-almost divisible
$\Cu(A)$, and let $B$ be simple and non-elementary.
If $\Fin(A)=\varnothing$, use Proposition~\ref{pass}(1).
Otherwise take $D$ from Lemma~\ref{base}. This algebra is simple,
separable and nuclear and satisfies \eqref{norm}. Since $D$ is full
and hereditary in $A\otimes\opK$, its Cuntz semigroup is $m$-almost
divisible. Nuclearity gives $T(D)=\QT(D)$ by
\cite{H,CE}. By Theorem~\ref{thm:gamma}, $D$ is uniformly McDuff.
For each $n\ge2$, lift a unital embedding $M_n\to D^\omega\cap D'$
by Lemma~\ref{qlift} to c.p.c.\ order zero maps $\phi_i:M_n\to D$.
Their commutators with $D$ tend to zero in norm along $\omega$,
and $\inf_{\tau\in T(D)}\tau(\phi_i(1))\to1$ along $\omega$ since
the unit values represent $1_{D^\omega}$. By separability, a
diagonal choice of indices gives both limits along an ordinary
sequence. Proposition~\ref{pass}(2) now gives tracial
$\JS$-stability of $D\otimes B$. Brown's stable isomorphism theorem
\cite[Theorem 2.8]{Brown} gives $D\otimes\opK\cong A\otimes\opK$.
Tensoring this isomorphism by $B$ and using
\cite[Corollary 3.8]{CLS} proves tracial $\JS$-stability of
$A\otimes B$.

Lemma~\ref{tzpure} gives pureness and strict comparison.
If $B$ is separable, the product is simple, separable and
non-elementary, the last assertion following from almost
divisibility and Lemma~\ref{smallclass}. Section~\ref{tracialdef}
therefore gives tracial approximate divisibility. For separable
nuclear $B$, \cite[Theorem~A]{CLS} gives $\JS$-stability.
\end{proof}

\phantomsection\label{proofA}
\begin{proof}[Proof of Theorem~\ref{mainA}]
Let $A$ and $B$ be simple separable nuclear non-elementary
$C^*$-algebras with $A$ of stable rank one. By Theorem~\ref{mainB},
$\Cu(A)$ is almost divisible. Applying Theorem~\ref{mainD} with
$m=0$ gives \eqref{eq:absorption}. Since $A\otimes B$ is simple,
separable and nuclear, \cite[Theorem~B]{CETWW} in the unital case
and \cite[Theorem~A]{Dim} in general give the dimension bound.
\end{proof}

\subsection{Dichotomy of finiteness}
\begin{lemma}\label{proddichotomy}
Let $A$ be simple, separable and nuclear with $m$-almost divisible
$\Cu(A)$ for some finite $m\ge0$, and let $B$ be simple and
non-elementary. Then $A\otimes B$ is either purely infinite or of
stable rank one.
\end{lemma}
\begin{proof}
If $B$ is separable, Theorem~\ref{mainD} gives tracial approximate
divisibility of the simple separable product, so the dichotomy
follows from \cite[Corollary~6.5]{FLL}.

For arbitrary $B$, suppose $C=A\otimes B$ is not purely infinite.
By simplicity there are nonzero $a,b\in C_+$ with $a\not\precsim b$.
For $x\in C$, put all second coefficients of approximating sums
for $x,a,b$ in a separable simple non-elementary subalgebra
$B_0\subseteq B$. This uses the argument of Lemma~\ref{lem:hull}
with simplicity and nowhere scatteredness alone. The comparison
still fails in $A\otimes B_0$, so this subalgebra has stable rank one.
Approximating $x+\lambda1$ by invertibles in its unitization
proves the assertion for $C$. Here one may adjoin a new unit to
both algebras. For a unital algebra this only adds a direct
summand $\C$ and preserves stable rank one in both directions.
\end{proof}

Following Blanchard and Kirchberg \cite[Remark~3.7]{BK}, we call a
simple $C^*$-algebra $B$ \emph{stably finite} if every projection in
$M_n(B)$ is finite for every $n\ge1$, and \emph{stably infinite}
otherwise. A nonunital simple algebra $B$ is stably finite if and
only if its unitization $\widetilde B$ is stably finite. Indeed, if
$v\in M_n(\widetilde B)$ is a proper isometry, its scalar image
$u\in M_n(\C)$ is unitary. Thus $u^*v$ is a proper isometry in
$\widetilde{M_n(B)}$, and Blackadar \cite[Theorem~V.2.3.6]{Bla06}
applied to the simple algebra $M_n(B)$ gives an infinite projection
in $M_n(B)$. Conversely, any such projection remains infinite in
$M_n(\widetilde B)$. A purely infinite simple algebra is always
stably infinite, since it contains an infinite projection
\cite[Corollary~V.2.3.12]{Bla06}.

\begin{theorem}[Dichotomy of finiteness]\label{thm:dichotomy}
Let $A$ be a simple separable nuclear non-elementary $C^*$-algebra
of stable rank one and $B$ a simple non-elementary $C^*$-algebra.
Then $A\otimes B$ is pure and tracially $\JS$-stable, with strict
comparison. If $B$ is stably finite, then $A\otimes B$ has stable
rank one. Otherwise $A\otimes B$ is purely infinite. In particular,
\beq\label{eq:sr}
 \operatorname{sr}(A\otimes B)=1
 \quad\Longleftrightarrow\quad B\text{ is stably finite}.
\eneq
\end{theorem}
\begin{proof}
Theorems~\ref{mainB} and~\ref{mainD} give the first assertion.
By Lemma~\ref{proddichotomy}, it remains to decide when $A\otimes B$
is purely infinite. If $B$ is stably infinite, then $A\otimes B$
is purely infinite by Blanchard and Kirchberg
\cite[Corollary~3.11(i)]{BK}. If $B$ is stably finite, it admits
a faithful semifinite lower semicontinuous $2$-quasitrace by
\cite[Remark~2.27(viii)]{BK}. The algebra $A$ is nuclear and is stably
finite by stable rank one. Hence \cite[Corollary~3.11(iv)]{BK}, with the factors interchanged,
rules out pure infiniteness of $A\otimes B$. A nonzero purely infinite
simple algebra cannot have stable rank one, since stable rank one
implies stable finiteness. This proves \eqref{eq:sr}.
\end{proof}

Kirchberg \cite[Theorem~E(i)]{Kir} proved that the tensor product
of two simple non-elementary $C^*$-algebras is purely infinite if
either factor is stably infinite. R{\o}rdam
\cite[Proposition~2.7]{R06} records this result and the complementary
assertion that the product is stably finite if both factors are
exact and stably finite. The following consequence of
Theorem~\ref{thm:dichotomy} assumes nuclearity of one factor and
imposes no exactness assumption on the other. Its unital case
answers Blackadar and R{\o}rdam's Question~5.5(i) \cite{BRqt}
affirmatively.

\begin{corollary}[Finiteness of tensor products]\label{cor:BR}
Let $A$ and $B$ be simple non-elementary $C^*$-algebras, at least
one of which is nuclear. Then $A\otimes B$ is either stably finite
or purely infinite. More precisely,
\beq\nonumber
 A\otimes B\text{ is stably finite}
 \quad\Longleftrightarrow\quad
 A\text{ and }B\text{ are both stably finite}.
\eneq
\end{corollary}
\begin{proof}
If either factor is stably infinite, Kirchberg's theorem gives
pure infiniteness of $A\otimes B$, so $A\otimes B$ is stably infinite.

Suppose that both factors are stably finite and, by symmetry, that
$A$ is nuclear. First assume that $A$ is separable. Let $U$ be the
UHF algebra of type $2^\infty$. Since $U$ has stable rank one,
Theorem~\ref{thm:dichotomy} applied to $U$ and $A$ gives
$\operatorname{sr}(U\otimes A)=1$. The algebra $U\otimes A$ is
separable, nuclear and simple \cite[Corollary~II.9.5.3]{Bla06}.
To see that it is non-elementary, choose $a\in A_+$ of norm one
and put $b=(a-1/2)_+$. The hereditary subalgebra generated by
$(1_U\otimes a-1/2)_+=1_U\otimes b$ contains $u\otimes b$ for
every $u\in U$ and is therefore infinite-dimensional. In an
elementary algebra such a cutdown has finite rank and generates
a finite-dimensional hereditary subalgebra. Applying
Theorem~\ref{thm:dichotomy} again, now to $U\otimes A$ and $B$, gives
\beq\nonumber
 \operatorname{sr}(U\otimes A\otimes B)=1.
\eneq
Thus $U\otimes A\otimes B$ is stably finite. The embedding
$x\mapsto 1_U\otimes x$ preserves infinite projections at every
matrix level, so $A\otimes B$ is stably finite as well.

For general $A$, suppose that $M_n(A\otimes B)$ contains a projection
$p$ and a partial isometry $v$ with $v^*v=p$ and $vv^*<p$.
Approximate the entries of $p$ and $v$ by sequences of finite sums
of elementary tensors. The argument of Lemma~\ref{lem:hull}, using
separable inheritability of nuclearity \cite[II.8.5.8]{Bla06}
in place of stable rank one, gives a separable simple nuclear
non-elementary subalgebra $A_0\subseteq A$ containing all the first
tensor factors in these sums. Then $A_0$ is stably finite and
$p,v\in M_n(A_0\otimes B)$, contradicting the separable case.
\end{proof}

\begin{proof}[Alternative proof of Corollary~\ref{cor:BR}]
By the preceding reduction it suffices to treat the stably finite
case with $A$ separable and nuclear. For $U$ as above, $A\otimes U$
is nuclear and stably finite since it embeds in
$\widetilde A\otimes U=\varinjlim M_{2^n}(\widetilde A)$
\cite[Proposition~V.2.1.8]{Bla06}. Here $\widetilde A=A$ if $A$
is unital. Since $B$ admits a faithful semifinite lower semicontinuous
$2$-quasitrace \cite[Remark~2.27(viii)]{BK},
\cite[Corollary~3.11(iv)]{BK} rules out pure infiniteness of
$B\otimes(A\otimes U)$. If $A\otimes B$ were stably infinite,
\cite[Corollary~3.11(i)]{BK} applied to $A\otimes B$ and $U$
would give the opposite conclusion.
\end{proof}

\begin{remark}\label{rem:exact-factor}
In Theorem~\ref{thm:dichotomy} and Corollary~\ref{cor:BR}, exactness
of one factor cannot replace nuclearity, even when both factors
have stable rank one. To see this, consider the example of
Blackadar and R{\o}rdam \cite[Corollary~5.4]{BRqt}. Let $D$ be the
simple separable unital stably finite $C^*$-algebra of stable rank
one without tracial states from \cite[Proposition~5.3]{BRqt}. Put
\beq\nonumber
 A=C_r^*(\mathbb F_\infty),\qquad B=D\otimes U,
\eneq
where $U$ is the UHF algebra of type $2^\infty$. Both $A$ and $B$
are simple, separable and unital, and $A$ is exact. By Dykema,
Haagerup and R{\o}rdam \cite{DHR}, $A$ has stable rank one.
Stable rank one passes to matrix algebras and inductive limits,
so $B=\varinjlim M_{2^n}(D)$ also has stable rank one.
Since $D$ has no tracial state, $A\otimes D$ is properly infinite by the
Haagerup--Pop theorem \cite[Theorem~1.13]{BRqt}. Kirchberg's
theorem \cite[Theorem~E(i)]{Kir} therefore gives pure infiniteness
of $A\otimes B\cong (A\otimes D)\otimes U$.
\end{remark}

The non-elementary hypothesis is essential for the dichotomy.
R{\o}rdam \cite{R03} constructed a simple nuclear $C^*$-algebra
$D$ containing both a nonzero finite projection and an infinite
projection. Thus $\C\otimes D\cong D$ is neither stably finite nor
purely infinite.

If $A$ is simple, separable and non-elementary with
$\Fin(A)=\varnothing$, then $A$ is stably infinite by
\cite[Remark~2.27(viii)]{BK}. For every simple non-elementary $B$,
Blanchard and Kirchberg \cite[Corollary~3.11(i)]{BK} then give pure
infiniteness of $A\Min B$ directly.

\section{Applications and further questions}\label{consequences}

\subsection{Growth rank, nuclear dimension and factorization}
\begin{corollary}\label{cor:growth}
Let $A$ be simple, separable, nuclear and non-elementary. If $A$
has stable rank one or $\Cu(A)$ is $m$-almost divisible for some
finite $m\ge0$, then $\operatorname{gr}(A)$ is one if $A$ is
$\JS$-stable and two otherwise. Moreover,
$\dim_{\mathrm{nuc}}(A^{\otimes n})\le1$ for all $n\ge2$.
\end{corollary}
\begin{corollary}\label{dim}
Let $A$ be a simple separable nuclear $C^*$-algebra with
$m$-almost divisible $\Cu(A)$ for some $m\in\N\cup\{0\}$. Let $B$
be a simple separable non-elementary $C^*$-algebra. Then $A\otimes B$
is tracially approximately divisible and satisfies (TAD), (TAD-2)
and (TAD-3). In particular, $A\otimes B$ is either purely infinite or
of stable rank one. If $B$ is also nuclear, then
$\dim_{\mathrm{nuc}}(A\otimes B)\le1$.
\end{corollary}
\begin{corollary}\label{factor}
Suppose $C\cong A\otimes B$ with $A,B$ simple, separable, nuclear
and non-elementary. If $C$ is not $\JS$-stable, then for every
finite $m\ge0$, neither $\Cu(A)$ nor $\Cu(B)$ is $m$-almost divisible.
The same obstruction holds for the Cuntz semigroups of all nonzero
hereditary subalgebras of their stabilizations.
In particular, neither factor has stable rank one.
\end{corollary}
\begin{proof}[Proof of Corollaries~\ref{cor:growth}--\ref{factor}]
By Theorem~\ref{mainB}, stable rank one gives almost divisibility
under the hypotheses of Corollary~\ref{cor:growth}.
Theorem~\ref{mainD} gives $\JS$-stability of $A^{\otimes 2}$,
hence of all higher powers. This determines the growth rank.
For the nuclear products in both corollaries,
Theorem~\ref{mainD} and \cite[Theorem~A]{Dim} give the dimension bounds. The other assertions of Corollary~\ref{dim}
follow from Theorem~\ref{mainD}, Section~\ref{tracialdef} and
Lemma~\ref{proddichotomy}. For Corollary~\ref{factor}, apply
Theorem~\ref{mainD} in both orders and use Theorem~\ref{mainB}.
The hereditary inclusions are full and induce $\Cu$-isomorphisms.
\end{proof}

For related results on stable rank and tracial approximation,
see \cite{LinSR,LinETR}.

\subsection{Infinite tensor products}
Dadarlat and Toms \cite{DT} studied $\JS$-absorption for infinite
tensor powers. For a sequence of different factors, the divisibility
hypothesis need only hold for one nuclear factor.

\begin{corollary}\label{infinite}
Let $(A_j)_{j\ge1}$ be simple separable unital algebras of dimension
greater than one. Suppose there are $k\ge1$ and $m\in\N\cup\{0\}$ such that
$A_k$ is nuclear and $\Cu(A_k)$ is $m$-almost divisible. Then the infinite tensor product
$\bigotimes_{j\ge1}A_j$ is tracially $\JS$-stable and has strict
comparison. If all the factors are nuclear, it absorbs $\JS$.
\end{corollary}
\begin{proof}
Separate $A_k$ and write $B$ for the product of the remaining
factors with the unital connecting maps. Every finite subproduct
is simple by the slice lemma. The inductive limit is simple since
any proper quotient map is isometric on each unital simple stage,
hence on their dense union. The dimensions of these stages are
unbounded, so $B$ is non-elementary. Apply Theorem~\ref{mainD}.
\end{proof}

\begin{remark}
Corollary~\ref{infinite} applies even when all factors other than
$A_k$ are matrix algebras. For a single matrix factor, however,
$\Cu(A\otimes M_r)\cong\Cu(A)$ sends $[x\otimes e_{11}]$ to $[x]$.
Thus extending Theorem~\ref{thm:external} to $B=M_r$ would imply
almost unperforation of $\Cu(A)$.
\end{remark}

\begin{corollary}\label{rrapp}
There exist infinite-dimensional simple separable unital
AH-algebras $A_j$, $j\ge1$, such that for every nonempty
proper subset $J\subset\N$ and each $m\in\N\cup\{0\}$, the semigroup
$\Cu(\bigotimes_{j\in J} A_j)$ fails to be $m$-almost divisible.
Consequently $\bigotimes_{j\in J} A_j$ does not have stable rank one.
This includes both finite and infinite $J$.
\end{corollary}
\begin{proof}
Use the sequence of Robert and R{\o}rdam
\cite[Theorem 7.17]{RR} whose full product fails to absorb $\JS$.
Put $C_J=\bigotimes_{j\in J}A_j$. For any such $J$, both $C_J$ and $C_{\N\setminus J}$ are simple by
the argument of Corollary~\ref{infinite}, and both are separable,
nuclear and infinite dimensional. The full product is isomorphic
to $C_J\otimes C_{\N\setminus J}$ by regrouping the finite tensor
stages. Corollary~\ref{factor} gives the conclusion.
\end{proof}

\ifdim\dimexpr\pagegoal-\pagetotal\relax<7\baselineskip\newpage\fi
\subsection{Examples}
\begin{remark}[Villadsen algebras of the first type]\label{rem:vil}
For $V$ as in Question~\ref{q:vil}, stable rank one
\cite[Proposition~10]{Villadsen} gives almost divisibility,
a unital embedding of $\JS$, uniform property $\Gamma$ and uniform
McDuffness by Theorems~\ref{mainB}, \ref{mainC} and~\ref{thm:gamma}.
Failure of strict comparison precludes $\JS$-stability
\cite[Theorem~4.5]{R04}. Thus $\operatorname{gr}(V)=2$, and
$V\otimes B$ absorbs $\JS$ for every $B$ as in Theorem~\ref{mainA}.
\end{remark}

\begin{remark}[Embedding and absorption]\label{rem:tomsclass}
In Toms' example \cite[Section~3]{TomsClass}, the constant matrices
form a unital subsystem with an infinite-dimensional UHF limit.
Hence $\JS$ also embeds unitally by \cite[Corollary~3.5(ii)]{ER}.
The algebra fails to absorb $\JS$, yet its tensor product with
every $B$ as in Theorem~\ref{mainA} absorbs $\JS$.
\end{remark}

\begin{remark}[The example of An, Gong and Liu]\label{exAGL}
The simple separable unital ASH-algebra $E$ of \cite[Theorem~A]{AGL}
has real rank zero and stable rank one. Its ordered $K_0$-group is
not weakly unperforated, ruling out $\JS$-stability. Almost divisibility follows from real rank zero
and nowhere scatteredness \cite[Theorem~9.1]{TVNS}, \cite[4.2]{APTV},
or from Theorem~\ref{mainB}. By Theorems~\ref{mainC} and~\ref{mainA},
$\JS$ embeds unitally into $E$ and $E\otimes B$ absorbs $\JS$ for
every $B$ as in Theorem~\ref{mainA}. Thus $\operatorname{gr}(E)=2$.
\end{remark}

\begin{remark}[Failure of uniform property $\Gamma$]\label{exToms}
Toms' simple separable unital AH-algebra $D$ \cite[Theorem~1]{TomsGamma}
lacks uniform property $\Gamma$. By Theorem~\ref{thm:gamma},
$\Cu(D)$ fails $m$-almost divisibility for every finite $m$.
Hence $D$ cannot have stable rank one by Theorem~\ref{mainB}.
\end{remark}

\subsection{Further questions}
Theorem~\ref{mainC} uses stable rank one to refine divisors and
realize a $\Cu$-morphism. We ask a special case of
\cite[Question~5.3]{RW}. Almost divisibility gives the required
divisors of $[1_A]$ in $W(A)$ by compactness of $[1_A]$ and
supremum density of $W(A)$ in $\Cu(A)$.
\begin{question}\label{q:divembed}
Let $A$ be a simple unital infinite-dimensional $C^*$-algebra.
If $\Cu(A)$ is almost divisible, must there be a unital embedding
$\JS\to A$?
\end{question}

Corollary~\ref{bothways} compares external products with a common
factor. What can be said for arbitrary positive elements?
\begin{question}\label{q:comparison}
Let $A$ and $B$ be simple non-elementary $C^*$-algebras and suppose
that $A$ has stable rank one. Must $A\Min B$ have strict comparison
in the sense of Section~\ref{func}?
\end{question}

\section*{Statements and Declarations}
\noindent\textit{Acknowledgement.} 
This research was supported by the Fundamental Research Funds for the
Central Universities.    

\noindent\textit{Use of artificial intelligence.}
ChatGPT (OpenAI, Astra 6.2 and Astra 6.3) was used interactively
to examine the author's observations and ideas,
explore possible approaches, develop and revise arguments,
identify related work, and draft and edit the manuscript.

\bigskip
Key Laboratory of Intelligent Computing and Applications 
(Tongji University), 
Ministry of Education,
School of Mathematical Sciences, 
Tongji University, 
1239 Siping Road, 
Yangpu District, 
Shanghai, China, 200092. 

E-mail: xuanlongfu@tongji.edu.cn. 
\end{document}